\documentclass[12pt,leqno]{amsart}
\usepackage{enumerate}
\usepackage{amsrefs}
\usepackage{amsfonts, amsmath, amssymb, amscd, amsthm, bm, cancel}
\usepackage{url}
\usepackage{graphicx}
\usepackage[
linktocpage=true,colorlinks,citecolor=magenta,linkcolor=blue,urlcolor=magenta]{hyperref}
\usepackage{multicol}
\usepackage{comment}
\usepackage[margin=1in]{geometry}
\makeatletter
\@namedef{subjclassname@2020}{\textup{2020} Mathematics Subject Classification}
\makeatother
\usepackage{enumitem}

\theoremstyle{plain} \newtheorem{theorem}{Theorem}[section]
\theoremstyle{plain} \newtheorem{proposition}[theorem]{Proposition}
\theoremstyle{plain} \newtheorem{problem}[theorem]{Problem}
\theoremstyle{definition} \newtheorem{definition}[theorem]{Definition}
\theoremstyle{plain} \newtheorem{corollary}[theorem]{Corollary}
\theoremstyle{plain} \newtheorem{lemma}[theorem]{Lemma}
\theoremstyle{plain} 
\theoremstyle{remark} \newtheorem{remark}[theorem]{Remark}
\theoremstyle{plain} \newtheorem{conjecture}{Conjecture}
 
 \newtheorem*{ack}{Acknowledgments}

 \numberwithin{equation}{section}
 \allowdisplaybreaks

\newcommand{\R}{\mathbb R}

\newcommand{\conv}{\operatorname{conv}}

\DeclareMathOperator{\tr}{tr}
\DeclareMathOperator{\Cov}{Cov}
\DeclareMathOperator{\diag}{diag}
\DeclareMathOperator{\Id}{Id}
\newcommand{\cK}{\mathcal K}
\newcommand{\MI}{M}
\newcommand{\EI}{\mathcal{E}_I}
\newcommand{\VI}{V_I}
\newcommand{\PI}{P_I}
\newcommand{\Dtwo}{D_2}

\newcommand{\dI}{d_I}

\begin{document}

\title[Volume inequalities and matrix Mahler conjectures for inertia ellipsoids]{Volume inequalities and matrix Mahler conjectures for inertia ellipsoids}

\author{Haizhong Li}
\address{Department of Mathematical Sciences, Tsinghua University, Beijing 100084, P.R. China}
\email{\href{mailto:lihz@tsinghua.edu.cn}{lihz@tsinghua.edu.cn}}

\author{Yao Wan}
\address{Department of Mathematics, The Chinese University of Hong Kong, Shatin, N.T., Hong Kong}
\email{\href{mailto:yaowan@cuhk.edu.hk}{yaowan@cuhk.edu.hk}}

\author{Yijia Zhang}
\address{Department of Mathematical Sciences, Tsinghua University, Beijing 100084, P.R. China}
\email{\href{mailto:zhang-yj23@mails.tsinghua.edu.cn}{zhang-yj23@mails.tsinghua.edu.cn}}


\maketitle

\begin{abstract}
For a convex body $K\subset\mathbb{R}^n$ with centroid $g_K$, let
\[
M(K)=\int_K (x-g_K)(x-g_K)^{\mathsf T}\,dx
\]
be its centered second-moment matrix.
The associated inertia ellipsoid is $\EI(K)=M(K)^{1/2}B_2^n$, and its volume is denoted by $\VI(K)=|\EI(K)|=|B_2^n|\det M(K)^{1/2}$. 
In this paper, we prove a Brunn-Minkowski-type inequality for the inertia volume
\[
\VI(K+L)^{\frac{1}{d_I}}
\geq \VI(K)^{\frac{1}{d_I}} + \VI(L)^{\frac{1}{d_I}},
\qquad
d_I=\frac{n(n+2)}{2}.
\]
Then we derive Minkowski inequalities for mixed inertia volumes and the inertia isoperimetric inequality. We also obtain a matrix-valued Brunn-Minkowski inequality for $M(K)$.

For origin-symmetric convex bodies, we study the inertia-volume product
\[
\PI(K)=\VI(K)\VI(K^\circ),
\]
which is invariant under centro-affine transformations.
Using a trace inequality of B\"or\"oczky, Patsalos and Saroglou \cite{BPS26}, we prove a Santal\'o-type inequality for $\PI(K)$, with equality if and only if $K$ is an origin-centered ellipsoid.
Furthermore, we formulate the matrix inertia Mahler conjecture for origin-symmetric convex bodies
\[
M(K^\circ)\succeq c_nM(K)^{-1},
\qquad c_n=\frac{2^{2n+1}}{3(n+2)!}.
\]
It implies the sharp trace and determinant lower bounds, and hence the conjectured lower bound for $\PI(K)$.
We prove this matrix conjecture in the planar and unconditional cases.
Finally, we show that the matrix inequality in dimension $n+1$ implies the symmetric volume Mahler inequality in dimension $n$, and derive a universal non-sharp lower bound for $\PI(K)$.
\end{abstract}

\section{Introduction}
\label{sec:introduction}

The Brunn-Minkowski inequality is one of the fundamental principles of convex geometry. It asserts that, for convex bodies $K,L\subset\mathbb R^n$,
\[
|K+L|^{\frac{1}{n}}\ge |K|^{\frac{1}{n}}+|L|^{\frac{1}{n}}.
\]
Its first variation gives Minkowski's inequality, and specialization to a Euclidean ball yields the classical isoperimetric inequality. 
These inequalities, together with their affine and functional extensions, form a central part of the Brunn-Minkowski theory; see, e.g., \cites{Gar02,BL76,Pre73,BF74} and Schneider's book \cite{Sch14}.
We denote by $\cK^n$ the class of all convex bodies in $\mathbb R^n$, and by $\cK_e^n$ the subclass of origin-symmetric convex bodies.

The purpose of this paper is to develop a parallel theory in which volume is replaced by a functional determined by centered second moments. For  $K\in\cK^n$, let
\[
g_K=\frac{1}{|K|}\int_Kx\,dx
\]
be its centroid and define its centered second-moment matrix by
\[
M(K)=\int_K(x-g_K)(x-g_K)^{\mathsf T}\,dx.
\]
Since $M(K)$ is positive definite, it has a unique positive-definite square root, denoted by $M(K)^{1/2}$. The associated origin-centered ellipsoid is
\[
\EI(K)=M(K)^{1/2}B_2^n.
\]
We call $\EI(K)$ the inertia ellipsoid of $K$ and denote its volume as
\[
\VI(K)=|\EI(K)|
      =\omega_n(\det M(K))^{\frac{1}{2}},
\]
where $\omega_n=|B_2^n|$. Moreover, its support function satisfies
\[
h_{\EI(K)}^2(u)=u^{\mathsf T} M(K)u=\int_K\langle x-g_K,u\rangle^2\,dx.
\]

Second-moment ellipsoids occur in the literature under several closely related normalizations and names, including the Legendre, covariance, and moment ellipsoids. Their origin is classical and is closely connected with the mechanics of inertia tensors. 
For a convex body $K$, the Legendre ellipsoid has the same normalized
centered second moment as $K$ in every direction.
The affine extremal property of the Legendre ellipsoid goes back to Blaschke's work on affine geometry \cite{Blaschke1918}; related determinant and random-simplex formulas can be traced to his work on Sylvester's problem \cite{Blaschke1917}.
These constructions were subsequently studied from the viewpoints of inertia, isotropic position, and the geometry of normed spaces; see, in particular, \cites{MP89,MP89a,Lud03,LYZ00,LYZ00b,LM93,Pet61}. 
Throughout this paper, we use the unnormalized convention $\EI(K)$ above. Then the covariance and Legendre ellipsoids are given by
\[
\mathcal E_{\mathrm{Cov}}(K)=|K|^{-\frac{1}{2}}\EI(K),
\qquad
\mathcal E_L(K)
=\left(\frac{n+2}{|K|}\right)^{\frac{1}{2}}\EI(K).
\]



With this convention, the affine behavior of the inertia volume is particularly transparent.
The centered second-moment matrix is translation invariant and satisfies
\[
M(TK)=|\det T|\,TM(K)T^{\mathsf T},\qquad T\in GL(n).
\]
Consequently,
\[
\VI(TK)=|\det T|^{\frac{n+2}{2}}\VI(K),\qquad
\VI(tK)=t^{d_I}\VI(K),
\]
where the exponent $d_I=\frac{n(n+2)}{2}$ is the natural homogeneity degree for the inertia volume.
Therefore, $\VI$ is a natural geometric functional, which motivates the study of geometric inequalities associated with it.

Our first main result is a Brunn-Minkowski inequality for the inertia volume.

\begin{theorem}
\label{thm:main}
For $K,L\in\cK^n$ and $\lambda\in(0,1)$,
\begin{equation}\label{ineq-det-BM}
    \VI\bigl((1-\lambda)K+\lambda L\bigr)^{\frac{1}{d_I}}
   \ge(1-\lambda)\VI(K)^{\frac{1}{d_I}} +\lambda\VI(L)^{\frac{1}{d_I}}.
\end{equation}
Equality holds if and only if $K$ and $L$ are homothetic.
\end{theorem}

The starting point is Hadwiger's directional second-moment inequality \cite{Had56}, which states that
\[
\begin{aligned}
&\bigl(u^{\mathsf T} M((1-\lambda)K+\lambda L)u\bigr)^{\frac{1}{n+2}}
\ge(1-\lambda)\bigl(u^{\mathsf T} M(K)u\bigr)^{\frac{1}{n+2}} +\lambda\bigl(u^{\mathsf T} M(L)u\bigr)^{\frac{1}{n+2}}
\end{aligned}
\]
for every $u\in\mathbb S^{n-1}$. We prove an algebraic determinant-transfer lemma that converts this inequality between quadratic forms into the determinant inequality \eqref{ineq-det-BM}.
Furthermore, we obtain a matrix counterpart of Hadwiger's inequality in Corollary~\ref{cor:matrix-bm}. That is,
\begin{equation*}
  M((1-\lambda)K+\lambda L) 
 \succeq  M(K)^{1/2}\Bigl((1-\lambda)I+\lambda\bigl(M(K)^{-1/2}M(L)M(K)^{-1/2}\bigr)^{1/(n+2)}\Bigr)^{n+2} M(K)^{1/2}.
\end{equation*}

The infinitesimal form of Theorem~\ref{thm:main} leads to a mixed theory.
For $K,L\in\cK_+^n$, define the first mixed inertia volume by
\[
V_{I,1}(K,L)=\frac{1}{d_I} \left.\frac{d}{dt}\right|_{t=0^+}\VI(K+tL).
\]
Then we obtain the integral representation
\[
\begin{aligned}
V_{I,1}(K,L)
=\frac{\VI(K)}{n(n+2)} \int_{\partial K}h_L(\nu_K(x)) \left\langle M(K)^{-1}(x-g_K),x-g_K \right\rangle \,d\mathcal H^{n-1}(x).
\end{aligned}
\]
as well as the Minkowski inequality
\[
V_{I,1}(K,L)
\geq \VI(K)^{1-\frac{1}{d_I}}\VI(L)^{\frac{1}{d_I}}.
\]
Taking $L=B_2^n$, we define the inertia surface area by
\[
S_I(K)=
\left.\frac{d}{dt}\right|_{t=0^+}\VI(K+tB_2^n)
=\frac{\VI(K)}{2} \int_{\partial K}\left\langle M(K)^{-1}(x-g_K),x-g_K\right\rangle\,d\mathcal H^{n-1}(x).
\]
Moreover, we obtain the inertia isoperimetric inequality
\[
S_I(K)
\ge d_I\,\VI(B_2^n)^{\frac1{d_I}} \VI(K)^{1-\frac1{d_I}}.
\]


\,

The relation between $\VI(K)$ and the classical volume $|K|$ can be expressed in terms of the isotropic constant $L_K$. Indeed,
\[
L_K^{2n}=\frac{\det M(K)}{|K|^{n+2}},
\]
and therefore
\[
\VI(K)=\omega_n L_K^n|K|^{\frac{n+2}{2}}.
\]
Blaschke's affine second-moment inequality \cite{Blaschke1918} then yields the sharp lower bound
\begin{equation}\label{ineq-VI-V}
    \VI(K)\ge (n+2)^{-\frac{n}{2}}|K|^{\frac{n+2}{2}},
\end{equation}
with equality if and only if $K$ is an ellipsoid. The recently resolved slicing conjecture \cites{KL24,Bizeul2025} provides a reverse estimate up to a universal exponential factor.

We next turn to polar bodies. For $K\in\cK_e^n$, let
\[
K^\circ=\{y\in\mathbb R^n:\langle x,y\rangle\le1,\,\forall x\in K\}
\]
and define the inertia-volume product
\[
\PI(K)=\VI(K)\VI(K^\circ),
\]
which is invariant under centro-affine transformations, i.e., under the action of $GL(n)$.

The classical Blaschke-Santal\'o inequality maximizes $|K||K^\circ|$ at ellipsoids. Ball \cites{Ball1986,Ball1988} conjectured the following Santal\'o-type inequality
\[
\int_K\int_{K^\circ}\langle x,y\rangle^2\,dy\,dx
\leq \int_{B_2^n}\int_{B_2^n}\langle x,y\rangle^2\,dy\,dx.
\]
This conjecture was recently proved by B\"or\"oczky, Patsalos, and Saroglou \cite{BPS26}. Related Ball-type inequalities in a different duality, for $\lambda$-convex bodies and their $\lambda$-duals (rather than the polar bodies $K^\circ$) were obtained by Mar\'in Sola \cite{MarinSola26}.

By using the trace inequality in \cite{BPS26}, we obtain the following inertia-volume analogue of the Blaschke-Santal\'o inequality.

\begin{theorem}
\label{thm:santalo}
For every $K\in\cK_e^n$,
\[
\PI(K) \le \PI(B_2^n).
\]
Equality holds if and only if $K$ is an origin-centered ellipsoid.
\end{theorem}

   By \eqref{ineq-VI-V}, Theorem~\ref{thm:santalo} directly implies the classical symmetric Blaschke-Santal\'o inequality.
   Moreover, it also has the following matrix form
   \begin{equation}
       M(K^\circ)\preceq \left(\frac{\omega_n}{n+2}\right)^2M(K)^{-1},
   \end{equation}
   with equality precisely for origin-centered ellipsoids; see Corollary \ref{cor:matrix-santalo}.

The reverse problem is a matrix Mahler-type conjecture for inertia ellipsoids. For $K\in\cK_e^n$, we have $g_K=0$ and then $M(K)=\int_K xx^{\mathsf T}\,dx$.
A direct calculation gives
\[
M(B_\infty^n)=\frac{2^n}{3}\Id,
\qquad
M(B_1^n)=\frac{2^{n+1}}{(n+2)!}\Id.
\]
Thus, the cube and the cross-polytope satisfy $M(B_1^n)=c_nM(B_\infty^n)^{-1}$, where $c_n$ is given by
\begin{equation}
\label{eq:cn}
c_n=\frac{2^{2n+1}}{3(n+2)!}.
\end{equation}
This suggests the following matrix strengthening of the inertia-volume conjecture.

\begin{conjecture}[Matrix inertia Mahler conjecture]
\label{conj:matrix-mahler}
For every $K\in\cK_e^n$,
\begin{equation}
\label{eq:matrix-mahler}
M(K^\circ)\succeq c_nM(K)^{-1}.
\end{equation}
The full matrix equality is attained exactly by linear images of Hanner polytopes.
\end{conjecture}

Here $\succeq$ denotes the Loewner order on symmetric matrices. Since the product $M(K)M(K^\circ)$ need not be symmetric, it is convenient to set 
$$A_K=M(K)^{1/2}M(K^\circ)M(K)^{1/2}.$$
Then \eqref{eq:matrix-mahler} is equivalent to $A_K\succeq c_n\Id$.
Taking traces and determinants gives, respectively, $$\tr\bigl(M(K)M(K^\circ)\bigr)\ge nc_n,\qquad
\det M(K)\det M(K^\circ)\ge c_n^n.$$
Since $\PI(K)=\omega_n^2\bigl(\det M(K)\det M(K^\circ)\bigr)^{1/2},$ we obtain 
$$\PI(K)\ge \omega_n^2c_n^{n/2}=\PI(B_\infty^n).$$
Therefore, the matrix conjecture implies the sharp inertia Mahler inequality.

Before presenting our results, let us recall the classical symmetric Mahler conjecture, which asserts that
\[
P(K)=|K|\,|K^\circ|\geq \frac{4^n}{n!}
\]
for every \(K\in\cK_e^n\), with equality attained by Hanner polytopes. 
Mahler \cite{Mahler39} proved it in dimension two.
In the unconditional case, Saint-Raymond \cite{SR81} proved the
inequality, while Meyer \cite{Mey86} and Reisner \cite{Rei87}
characterized equality.
Iriyeh and Shibata \cite{IS20} proved the symmetric case in dimension
three. Tointon \cite{To18} gave a probabilistic proof in the plane.
Every local minimizer of the volume product among origin-symmetric
planar convex bodies is a parallelogram; see B\"or\"oczky, Makai,
Meyer and Reisner \cite{BMMR13}, and Harrell, Henrot and Lamboley
\cite{HHL15}. More recently, Chen, Li, Xi and Xu \cite{CLXX26Sym} gave a new proof of the three-dimensional symmetric inequality via admissible shadow systems; in \cite{CLXX26}, they proved the full three-dimensional
Mahler conjecture for general convex bodies.
Very recently, preprints of OpenAI \cites{OA26MahlerSym,OA26MahlerGen} reported proofs of the symmetric and general cases in every dimension.
For general symmetric convex bodies, Kuperberg's reverse Santal\'o inequality \cite{Kup08} provides a non-sharp lower bound. These works concern the volume product \(P(K)\), not the matrix inequality in Conjecture~\ref{conj:matrix-mahler}. For a survey and further references, see \cite{FMZ23}.

First, adapting the local-minimization method to the directional moment product, we obtain the following planar matrix inertia Mahler inequality.

\begin{theorem}
\label{thm:planar}
For every $K\in\cK_e^2$,
\begin{equation}
\label{eq:planar-matrix}
M(K^\circ)\succeq\frac49M(K)^{-1}.
\end{equation}
If $K$ is not a parallelogram, the difference in \eqref{eq:planar-matrix} is positive definite. If $K$ is a parallelogram, full matrix equality holds. In particular,
\begin{equation}
\label{eq:planar-scalars}
\tr\bigl(M(K)M(K^\circ)\bigr)\geq\frac89,
\qquad
\det M(K)\det M(K^\circ)\geq\frac{16}{81}.
\end{equation}
Equality in either scalar inequality holds if and only if $K$ is a parallelogram.
\end{theorem}

\begin{corollary}
\label{cor:planar-PI}
For every $K\in\cK_e^2$, 
$$\PI(K)\geq\frac{4\pi^2}{9},$$
with equality if and only if $K$ is a parallelogram.
\end{corollary}

Next, we turn to the unconditional class, which can be treated in every dimension.

\begin{theorem}
\label{thm:unconditional-matrix}
For every linear image $K$ of an unconditional convex body in $\mathbb R^n$,
\begin{equation}
\label{eq:unconditional-matrix}
M(K^\circ)\succeq c_nM(K)^{-1}.
\end{equation}
Within this class, full matrix equality holds if and only if $K$ is a linear image of a Hanner polytope. For every other body in this class, the difference in \eqref{eq:unconditional-matrix} is positive definite. Consequently,
\begin{equation}
\label{eq:unconditional-scalars}
\tr\bigl(M(K)M(K^\circ)\bigr)\geq nc_n,
\qquad
\det M(K)\det M(K^\circ)\geq c_n^n.
\end{equation}
Equality in either scalar inequality holds if and only if $K$ is a linear image of a Hanner polytope.
\end{theorem}

\begin{corollary}
\label{cor:unconditional-PI}
For every linear image $K$ of an unconditional convex body in $\mathbb R^n$, 
$$\PI(K)\geq\omega_n^2c_n^{\frac{n}{2}}.$$
Equality holds if and only if $K$ is a linear image of a Hanner polytope.
\end{corollary}

The proof is based on the following coordinate block-lift. For each $i\in\{1,\ldots,n\}$, write $x=(\widehat{x},t)\in\mathbb R^{n-1}\times\mathbb R$ with $t$ in the $i$-th coordinate, and define
\[
\mathcal L_i(K)
=\left\{(\widehat{x},z)\in\mathbb R^{n-1}\times\mathbb R^3:(\widehat{x},\|z\|_\infty)\in K \right\}.
\]
If $K$ is unconditional, then $\mathcal L_i(K)\in\cK^{n+2}$ is also unconditional, and its polar is given by
\[
\mathcal L_i(K)^\circ
=\left\{(\widehat{y},w)\in\mathbb R^{n-1}\times\mathbb R^3:(\widehat{y},\|w\|_1)\in K^\circ\right\}.
\]
The volumes of these two lifts are related explicitly to the corresponding coordinate second moments of $K$ and $K^\circ$. The sharp volume Mahler inequality for unconditional bodies \cites{SR81,Mey86,Rei87} can then be applied coordinate by coordinate.
Since both moment matrices are diagonal, these inequalities are exactly the diagonal entries of $M(K^\circ)\succeq c_nM(K)^{-1}$.

Finally, we show that the matrix inequality in $\mathcal{K}^{n+1}_e$ implies the classical symmetric volume Mahler inequality in $\mathcal{K}^{n}_e$.

\begin{theorem}
\label{thm:volume-implication}
If the matrix inequality in Conjecture~\ref{conj:matrix-mahler} holds in dimension $n+1$, then every $K\in\cK_e^n$ satisfies
\[
P(K)=|K|\,|K^\circ|\geq\frac{4^n}{n!}.
\]
For this implication, it suffices to assume the matrix inequality on cylinders $K\times[-1,1]$, and only in their last coordinate.
\end{theorem}

We also formulate nonsymmetric versions based on the Santal\'o polar $K^s=(K-s(K))^\circ$ and related conjectures for the product $L_KL_{K^s}$, or $L_KL_{K^\circ}$ in the symmetric setting.

The paper is organized as follows. 
Section~\ref{sec:preliminaries} collects basic facts about centered second-moment matrices and inertia ellipsoids. 
In Section~\ref{sec:inertia-volume}, we recall Hadwiger's directional inequalities, establish the determinant-transfer lemma, and prove Theorem~\ref{thm:main}. 
In Section~\ref{sec:mixed}, we develop the theory of first variations and mixed inertia volumes, and prove the associated Minkowski and isoperimetric inequalities. 
Section~\ref{sec:affine-moment} relates inertia volume to classical volume through the isotropic constant. 
In Section~\ref{sec:santalo}, we give proofs of Theorem~\ref{thm:santalo} and its matrix and determinant forms. 
In Section~\ref{sec:mahler}, we study the matrix Mahler conjecture, its scalar consequences and the Hanner polytopes.
In Sections~\ref{sec:planar} and~\ref{sec:unconditional}, we prove the planar and unconditional cases, respectively. 
Section~\ref{sec:volume} establishes Theorem~\ref{thm:volume-implication} and its relation with the classical volume Mahler conjecture, and Section~\ref{sec:further} discusses further problems.

\begin{ack}
	  H. Li and Y. Zhang were supported by NSFC grant No. 12471047.
    Y. Wan was supported by Hong Kong RGC grants No. 14300623, No. 14304225, and No. 14308325.
\end{ack}

\section{Preliminaries}
\label{sec:preliminaries}

We begin by recalling the notation and elementary facts from convex geometry. We write $\langle\cdot,\cdot\rangle$ and $|\cdot|$ for the Euclidean inner product and norm on $\mathbb R^n$, respectively. The Euclidean unit ball and unit sphere are denoted by
\[
B_2^n=\{x\in\mathbb R^n:|x|\le 1\},
\qquad
\mathbb{S}^{n-1}=\partial B_2^n,
\]
and we put $\omega_n=|B_2^n|$. Lebesgue measure in $\mathbb R^n$ is also denoted by $|\cdot|$.
We also write
\[
B_\infty^n=[-1,1]^n,
\qquad
B_1^n=\left\{x\in\mathbb R^n:\sum_{i=1}^n|x_i|\le1\right\}
\]
for the cube and the cross-polytope.
The group of invertible linear transformations of $\mathbb R^n$ is denoted by $GL(n)$.
For symmetric matrices $A$ and $B$, we use the Loewner order
\[
A\preceq B
\quad\Longleftrightarrow\quad
u^{\mathsf T} Au\le u^{\mathsf T} Bu, \qquad\forall u\in\mathbb R^n.
\]
We write $A\prec B$ if $B-A$ is positive definite. 

\subsection{Convex bodies}\,

A convex body is a compact convex set with nonempty interior. We denote the class of all convex bodies in $\mathbb R^n$ by $\cK^n$. The subclasses of convex bodies containing the origin in their interiors and of origin-symmetric convex bodies are denoted by $\cK_o^n$ and $\cK_e^n$, respectively.
When regularity is required, $\cK_+^n$ denotes the class of convex bodies with $C^2$ boundary and everywhere positive Gauss curvature.

For $K\in\cK_o^n$, its support function is defined by
\[
h_K(u)=\max_{x\in K}\langle x,u\rangle,
\qquad u\in \mathbb{S}^{n-1},
\]
and its polar body is defined by
\[K^\circ
=\{y\in\mathbb R^n:\langle x,y\rangle\le1,\,\forall x\in K\}.
\]
For $K,L\in\cK^n$ and $a,b\ge0$, the Minkowski combination is
\[
aK+bL=\{ax+by:x\in K,\ y\in L\}.
\]
Moreover, for $K,L\in\cK_o^n$ and $p>0$, their $L_p$ combination is defined by
\[
 a\cdot K+_p b\cdot L
 =\bigcap_{u\in \mathbb{S}^{n-1}}
    \left\{ x\in\mathbb R^n: \langle x,u\rangle \le\bigl(a h_K(u)^p+b h_L(u)^p\bigr)^{\frac{1}{p}}\right\}.
\]

A convex body $K\in\cK^n$ is called \textit{unconditional} if it is invariant under reflections in the coordinate hyperplanes. Equivalently, its support function satisfies
\[
 h_K(\varepsilon_1x_1,\ldots,\varepsilon_nx_n)
 =h_K(x_1,\ldots,x_n)
\]
for every choice of signs $\varepsilon_i\in\{-1,1\}$. Its polar is unconditional as well.

A coordinate Hanner polytope is obtained recursively from origin-centered coordinate intervals by the operations $E\oplus_\infty F=E\times F$ and $E\oplus_1 F=\conv\bigl((E\times\{0\})\cup(\{0\}\times F)\bigr)$ in complementary coordinate subspaces. A Hanner polytope is a linear image of a coordinate Hanner polytope.

An origin-centered ellipsoid is a linear image of the Euclidean unit ball:
\[
E=AB_2^n, \qquad A\in GL(n).
\]
Equivalently, there exists a positive-definite matrix $S$ such that
\[
E=S^{1/2}B_2^n
=\{x\in\mathbb R^n:x^{\mathsf T} S^{-1}x\le1\}.
\]
Its support function and volume are
\[
h_E(u)=|A^{\mathsf T} u|=\sqrt{u^{\mathsf T} Su},
\qquad
|E|=\omega_n|\det A|=\omega_n(\det S)^{\frac{1}{2}}.
\]

\subsection{Centered second-moment matrix}\,

For $K\in\cK^n$, let
\[
g_K=\frac{1}{|K|}\int_Kx\,dx
\]
be its centroid, and define the centered second-moment matrix by
\[
M(K)=\int_K(x-g_K)(x-g_K)^{\mathsf T}\,dx.
\]
Thus, for every $u\in\mathbb R^n$,
\[
u^{\mathsf T} M(K)u
=
\int_K\langle x-g_K,u\rangle^2\,dx.
\]
By definition, $M(K)$ is positive definite and is translation invariant.
It is the unnormalized covariance matrix of the uniform measure on $K$, while the normalized covariance matrix is
\[
\Cov(K)=\frac{M(K)}{|K|}.
\]

We have the following basic properties of $M(K)$.
\begin{proposition}\label{prop:basic-M}
For $K\in\cK^n$, $M(K)$ satisfies
\[
M(TK)=|\det T|\,T M(K)T^{\mathsf T},\quad \forall\, T\in GL(n).
\]
In particular, $M(tK)=t^{n+2}M(K)$. Moreover, for every $u\in\mathbb R^n$,
\[
u^{\mathsf T} M(K)u
=\min_{y\in\mathbb R^n} \int_K\langle x-y,u\rangle^2\,dx,
\]
with the minimizer $y=g_K$.
\end{proposition}

\begin{proof}
Let $F(x)=Tx$. Since $g_{TK}=Tg_K$, the change of variables $y=F(x)$ gives
\[
\begin{aligned}
M(TK)
&=\int_{TK}(y-g_{TK})(y-g_{TK})^{\mathsf T}\,dy\\
&=|\det T|\int_KT(x-g_K)(x-g_K)^{\mathsf T} T^{\mathsf T}\,dx\\
&=|\det T|\,T M(K)T^{\mathsf T}.
\end{aligned}
\]
Since $\int_K (x-g_K)\,dx=0$, we have
\[
\int_K\langle x-y,u\rangle^2\,dx
=u^{\mathsf T} M(K)u+|K|\langle y-g_K,u\rangle^2,
\]
which proves the variational characterization.
\end{proof}

\subsection{Inertia ellipsoid}\,

In this paper, the (unnormalized) inertia ellipsoid of $K$ is defined by
\[
\EI(K)=M(K)^{1/2}B_2^n
=\{x\in\mathbb R^n:x^{\mathsf T} M(K)^{-1}x\le1\}.
\]
Its support function satisfies
\[
h_{\EI(K)}(u)^2=u^{\mathsf T} M(K)u.
\]
The associated inertia volume is given by
\[
\VI(K)=|\EI(K)|
= \omega_n(\det M(K))^{\frac{1}{2}}.
\]
Since $M(tK)=t^{n+2}M(K)$, we have
\[
\VI(tK)=t^{\frac{n(n+2)}{2}}\VI(K).
\]

The inertia ellipsoid is translation invariant and transforms affinely. That is,
\[
\EI(TK+a)=|\det T|^{\frac{1}{2}}T \EI(K).
\]
Thus
\[
\VI(TK+a)
=|\det T|^{\frac{n+2}{2}}\VI(K).
\]
Moreover, we have the following strict Loewner monotonicity.

\begin{theorem}\label{thm:loewner}
If $K,L\in\cK^n$ and $K\subset L$, then
\[
M(K)\preceq M(L).
\]
If $K\subsetneq L$, then
\[
M(K)\prec M(L).
\]
Consequently,
\[
\EI(K)\subset \EI(L),
\qquad \VI(K)\le\VI(L),
\]
with strict volume inequality when $K\subsetneq L$.
\end{theorem}

\begin{proof}
Fix $u\in\mathbb R^n$ and let $y=g_L$. By the variational
characterization,
\[
u^{\mathsf T} M(K)u
\le \int_K\langle x-g_L,u\rangle^2\,dx,
\]
whereas $u^{\mathsf T} M(L)u=\int_L\langle x-g_L,u\rangle^2\,dx.$
Hence
\[
u^{\mathsf T}\bigl(M(L)-M(K)\bigr)u
\ge \int_{L\setminus K} \langle x-g_L,u\rangle^2\,dx
\ge0.
\]
This proves $M(K)\preceq M(L)$. If $K\subsetneq L$ and $u\ne0$, then $L\setminus K$ contains a set of positive measure, and the affine function $x\mapsto\langle x-g_L,u\rangle$ cannot vanish identically there. Hence the last integral is strictly positive, proving $M(K)\prec M(L)$.
\end{proof}

The covariance ellipsoid and the Legendre ellipsoid are respectively defined by
\[
\mathcal{E}_{\mathrm{Cov}}(K)=\Cov(K)^{1/2}B_2^n,
\qquad
\mathcal{E}_L(K)=\sqrt{n+2}\,\mathcal{E}_{\mathrm{Cov}}(K).
\]
Equivalently,
\[
\mathcal{E}_L(K)
=\left(\frac{n+2}{|K|}\right)^{\frac{1}{2}}\EI(K).
\]
By affine covariance, if $E$ is an origin-centered ellipsoid, then
\[
\mathcal{E}_L(E)=E.
\]

\section{The Brunn-Minkowski inequality for the inertia volume}
\label{sec:inertia-volume}

\subsection{Directional moment inequalities}\,

Hadwiger's directional moment inequality \cite{Had56} takes the
following form; see also \cite{LWZ26}. The equality condition is not
stated in \cite{Had56} and is proved below.

\begin{theorem}[\cite{Had56}]\label{thm:hadwiger-1}
Let $K,L\in\cK^n$, let $u\in \mathbb{S}^{n-1}$, and let $\lambda\in (0,1)$. Set $K_\lambda=(1-\lambda)K+\lambda L.$
Then 
\begin{equation}\label{ineq-direction-moment}
    \left(\int_{K_\lambda} \langle x-g_{K_\lambda},u\rangle^2\,dx\right)^{\frac{1}{n+2}}
    \geq (1-\lambda) \left(\int_{K} \langle x-g_{K},u\rangle^2\,dx\right)^{\frac{1}{n+2}}
    + \lambda \left(\int_{L} \langle x-g_{L},u\rangle^2\,dx\right)^{\frac{1}{n+2}}
\end{equation}
Equivalently, in terms of the centered second-moment matrix,
\begin{equation}\label{ineq-direction-MK}
     \bigl(u^{\mathsf T} M(K_\lambda)u\bigr)^{\frac{1}{n+2}}
\ge (1-\lambda)\bigl(u^{\mathsf T} M(K)u\bigr)^{\frac{1}{n+2}}
+ \lambda\bigl(u^{\mathsf T} M(L)u\bigr)^{\frac{1}{n+2}}.
\end{equation}
Equality holds if and only if $K$ and $L$ are homothetic.
\end{theorem}

\begin{proof}
For a convex body $M$, we define
\[
T(M,u)=\int_M\langle x-g_M,u\rangle^2\,dx.
\]
For a hyperplane $E$ orthogonal to $u$, denote
\[
T_\pm^E(M)
=
\int_{M\cap H_\pm}\operatorname{dist}(x,E)^2\,dx,
\qquad
T_E(M)=T_+^E(M)+T_-^E(M),
\]
where $H_+$ and $H_-$ are the two closed half-spaces bounded by $E$.

Let $E$ be the hyperplane orthogonal to $u$ passing through $g_{K_{\lambda}}$. By translating $K$ and $L$ in opposite directions along $u$, without changing $K_{\lambda}$, we may arrange that
\begin{equation}\label{eq:balanced-ratio}
\frac{T_+^E(K)}{T_-^E(K)}=\frac{T_+^E(L)}{T_-^E(L)}.
\end{equation}
We keep the same notation for the translated bodies.
For $M\subset H_+$, consider the lift
\[
M^* =\left\{(x,s,t)\in\mathbb R^n\times\mathbb R^2: x\in M,\quad 0\leq s,t\leq \operatorname{dist}(x,E)\right\}.
\]
This is a convex body in $\mathbb R^{n+2}$ and $|M^*|=T_+^E(M)$. Moreover,
\[
(1-\lambda) (K\cap H_+)^*+\lambda (L\cap H_+)^* \subset (K_{\lambda}\cap H_+)^*.
\]
Hence the Brunn-Minkowski inequality in $\mathbb{R}^{n+2}$ gives
\[
T_+^E(K_{\lambda})^{\frac1{n+2}}
\geq (1-\lambda)T_+^E(K)^{\frac1{n+2}} +\lambda T_+^E(L)^{\frac1{n+2}}.
\]
The same argument on $H_-$ yields
\[
T_-^E(K_{\lambda})^{\frac1{n+2}}
\geq (1-\lambda)T_-^E(K)^{\frac1{n+2}} +\lambda T_-^E(L)^{\frac1{n+2}}.
\]
By \eqref{eq:balanced-ratio}, the vectors $(T_+^E(K)^{\frac1{n+2}},T_-^E(K)^{\frac1{n+2}})$ and $(T_+^E(L)^{\frac1{n+2}},T_-^E(L)^{\frac1{n+2}})$ are positively proportional. Thus, we obtain
\begin{align*}
    &T(K_{\lambda},u)^{\frac1{n+2}}=T_E(K_{\lambda})^{\frac1{n+2}}\\
    \geq & \left[\left((1-\lambda)T_+^E(K)^{\frac1{n+2}} +\lambda T_+^E(L)^{\frac1{n+2}}\right)^{n+2}+ \left((1-\lambda)T_-^E(K)^{\frac1{n+2}} +\lambda T_-^E(L)^{\frac1{n+2}}\right)^{n+2} \right]^{\frac1{n+2}}\\
= & (1-\lambda)T_E(K)^{\frac1{n+2}}+\lambda T_E(L)^{\frac1{n+2}}.
\end{align*}
Since $E$ passes through $g_{K_{\lambda}}$, the parallel-axis identity gives
\[
T_E(M) =T(M,u)+|M|\,\operatorname{dist}(g_M,E)^2 \geq T(M,u).
\]
Using the translation invariance of $T(M,u)$, we prove \eqref{ineq-direction-moment}.

Suppose that equality holds in \eqref{ineq-direction-moment}. Then equality holds at every step of the preceding argument. In particular, we have
\[
T_E(K)=T(K,u),\qquad T_E(L)=T(L,u),
\]
and hence $g_K,g_L\in E.$ Thus, $K\cap E$ and $L\cap E$ have nonempty relative interiors in $E$.
Equality also holds in the Brunn-Minkowski inequalities for the lifts on both sides of $E$. On the positive side, the equality case of Brunn-Minkowski implies
\[
 (L\cap H_+)^*=r_+ (K\cap H_+)^*+w_+
\]
for some $r_+>0$ and $w_+\in\mathbb{R}^{n+2}$.
Since both lifted bodies have minimum $s$- and $t$-coordinates equal to zero, the corresponding components of $w_+$ vanish. Projecting onto $\mathbb R^n$ and comparing the fibers of the lifts gives
\[
L\cap H_+=r_+(K\cap H_+)+v_+, \qquad v_+\in E.
\]
Similarly,
\[
L\cap H_-=r_-(K\cap H_-)+v_-,\qquad v_-\in E.
\]
Taking volumes of the lifted bodies yields
\[
T_+^E(L)=r_+^{n+2}T_+^E(K),
\qquad
T_-^E(L)=r_-^{n+2}T_-^E(K).
\]
Together with \eqref{eq:balanced-ratio}, this implies $r_+=r_-=:r.$
Let $C=K\cap E$ and $D=L\cap E$. Since $v_+,v_-\in E$, the two half-body relations give
\[
D=rC+v_+=rC+v_-.
\]
It follows that $v_+=v_-=:v$. Consequently, we obtain
\[
L=(L\cap H_+)\cup (L\cap H_-)
=(r(K\cap H_+)+v)\cup(r(K\cap H_-)+v)
=rK+v.
\]
Thus $K$ and $L$ are homothetic.
Conversely, if $K$ and $L$ are homothetic, then the $(n+2)$-homogeneity and translation invariance of $T(M,u)$ immediately give equality in \eqref{ineq-direction-moment}.
\end{proof}

For completeness, we also recall Hadwiger's Brunn-Minkowski inequality for the polar moment of inertia.


\begin{theorem}[\cite{Had56}]\label{thm:hadwiger-2}
Under the assumptions of Theorem \ref{thm:hadwiger-1}, 
\begin{equation*}
    \left(\int_{K_\lambda} | x-g_{K_\lambda}|^2\,dx\right)^{\frac{1}{n+2}}
    \geq (1-\lambda) \left(\int_{K} | x-g_{K}|^2\,dx\right)^{\frac{1}{n+2}}
    + \lambda \left(\int_{L} | x-g_{L}|^2\,dx\right)^{\frac{1}{n+2}}
\end{equation*}
Equivalently, in terms of the centered second-moment matrix,
\begin{equation*}
   \bigl(\tr M(K_\lambda)\bigr)^{\frac{1}{n+2}}
    \ge
    (1-\lambda)\bigl(\tr M(K)\bigr)^{\frac{1}{n+2}}
    +\lambda\bigl(\tr M(L)\bigr)^{\frac{1}{n+2}}.
\end{equation*}
Equality holds if and only if $K$ and $L$ are homothetic.
\end{theorem}

The directional inequality also yields an inclusion for inertia ellipsoids. 

\begin{corollary}\label{cor:inertia-inclusion}
For $K,L\in\cK^n$ and $\lambda\in (0,1)$,
\begin{equation}\label{inertia-inclusion}
    (1-\lambda)\cdot \EI(K)+_{\frac{2}{n+2}}\lambda\cdot \EI(L)
    \subseteq \EI\bigl((1-\lambda)K+\lambda L\bigr).
\end{equation}
Equality holds if and only if $K$ and $L$ are homothetic.
\end{corollary}

\begin{proof}
Set $K_{\lambda}=(1-\lambda)K+\lambda L$. By the definition of the inertia ellipsoid,
\[
h_{\EI(K)}(u)^2=u^{\mathsf T} M(K)u.
\]
Consequently, by \eqref{ineq-direction-MK}, we obtain
\[
h_{\EI(K_\lambda)}(u)^{\frac{2}{n+2}}
\ge (1-\lambda)h_{\EI(K)}(u)^{\frac{2}{n+2}} +\lambda h_{\EI(L)}(u)^{\frac{2}{n+2}},
\]
which implies \eqref{inertia-inclusion}. The function defining the Wulff
shape on the left lies between the support functions of both sides of \eqref{inertia-inclusion}. If equality in
\eqref{inertia-inclusion} holds, then for every $u\in\mathbb{S}^{n-1}$,
\[
    \bigl(u^{\mathsf T} M(K_\lambda)u\bigr)^{\frac{1}{n+2}}
    =(1-\lambda)\bigl(u^{\mathsf T} M(K)u\bigr)^{\frac{1}{n+2}}
    +\lambda\bigl(u^{\mathsf T} M(L)u\bigr)^{\frac{1}{n+2}}.
\]
By the equality condition of Theorem \ref{thm:hadwiger-1}, this is equivalent to $K$ and $L$ being homothetic. The converse is immediate.
\end{proof}

\subsection{An algebraic determinant lemma}\,

The following lemma transfers a pointwise inequality between quadratic forms to an inequality between determinants.

\begin{lemma}\label{lem:determinant-transfer}
Let $A,B,C$ be positive-definite symmetric $n\times n$ matrices and let $\alpha>0$. Suppose that
\[
(v^{\mathsf T} Cv)^\alpha
\geq (v^{\mathsf T} Av)^\alpha+(v^{\mathsf T} Bv)^\alpha,
\qquad \forall v\in \mathbb{S}^{n-1}.
\]
Then
\begin{equation}\label{ineq-det-alphan}
    (\det C)^{\frac{\alpha}{n}}
\ge (\det A)^{\frac{\alpha}{n}}+ (\det B)^{\frac{\alpha}{n}}.
\end{equation}
Moreover, equality holds in \eqref{ineq-det-alphan} if and only if there exist $a,b>0$ with $a^\alpha+b^\alpha=1$, such that $A=aC$ and $B=bC$.
\end{lemma}

\begin{proof}
The assumed inequality is homogeneous, so it holds for every $v\in\mathbb R^n$. Substituting $v=C^{-1/2}w$ gives
\[
|w|^{2\alpha}
\ge \bigl(w^{\mathsf T} C^{-1/2}AC^{-1/2}w\bigr)^\alpha
+\bigl(w^{\mathsf T} C^{-1/2}BC^{-1/2}w\bigr)^\alpha.
\]
For $w\in \mathbb{S}^{n-1}$, set
\[
A_0=C^{-1/2}AC^{-1/2},
\qquad B_0=C^{-1/2}BC^{-1/2}.
\]
Integrating over $\mathbb{S}^{n-1}$ with respect to the normalized measure $\sigma$ yields
\[
\int_{\mathbb{S}^{n-1}}(w^{\mathsf T} A_0w)^\alpha\,d\sigma(w)
+ \int_{\mathbb{S}^{n-1}}(w^{\mathsf T} B_0w)^\alpha\,d\sigma(w)
\leq 1.
\]

For any positive-definite symmetric matrix $D$, we have
\begin{equation}\label{ineq-int-det}
    \int_{\mathbb{S}^{n-1}}(w^{\mathsf T} Dw)^\alpha\,d\sigma(w)
   \geq (\det D)^{\frac{\alpha}{n}}.
\end{equation}
Indeed, after diagonalizing $D=\operatorname{diag}(d_1,\ldots,d_n)$, the weighted arithmetic-geometric mean inequality gives
\[
w^{\mathsf T} Dw
= \sum_{i=1}^n d_iw_i^2
\ge \prod_{i=1}^n d_i^{w_i^2}.
\]
Therefore, we get
\[
\int_{\mathbb{S}^{n-1}}\log(w^{\mathsf T} Dw)\,d\sigma(w)
\ge \frac{1}{n}\log\det D.
\]
Since $\alpha>0$ and the function $\varphi(t)= e^{\alpha t}$ is strictly convex, Jensen's inequality then proves \eqref{ineq-int-det}.
Equality holds if and only if $w^{\mathsf T} Dw$ is constant on $\mathbb{S}^{n-1}$, which is equivalent to $D=d\,\mathrm{Id}$ for some $d>0$.

Applying \eqref{ineq-int-det} to $A_0$ and $B_0$, we obtain
\[
 (\det A_0)^{\frac{\alpha}{n}}+(\det B_0)^{\frac{\alpha}{n}}
 \le 1,
\]
which is equivalent to \eqref{ineq-det-alphan}. Moreover, equality holds
if and only if equality holds in \eqref{ineq-int-det} for both $A_0$ and
$B_0$. Hence $A_0=aI$ and $B_0=bI$ for some $a,b>0$, and equality in the integrated pointwise inequality gives $a^\alpha+b^\alpha=1$. Thus $A=aC$ and $B=bC$ with $a^\alpha+b^\alpha=1$.
Conversely, these conditions give equality throughout, completing the proof.
\end{proof}

\subsection{The Brunn-Minkowski inequality for the inertia volume}\,

\begin{proof}[Proof of Theorem~\ref{thm:main}]
Set $K_\lambda=(1-\lambda)K+\lambda L.$ By Hadwiger's inequality \eqref{ineq-direction-MK},
\[
\bigl(u^{\mathsf T} M(K_\lambda)u\bigr)^{\frac{1}{n+2}}
\ge (1-\lambda)\bigl(u^{\mathsf T} M(K)u\bigr)^{\frac{1}{n+2}}
+ \lambda\bigl(u^{\mathsf T} M(L)u\bigr)^{\frac{1}{n+2}}.
\]
Using Lemma~\ref{lem:determinant-transfer} with $\alpha=\frac{1}{n+2}$, we obtain
\begin{align*}
    \det \left(M(K_\lambda)\right)^{\frac{1}{n(n+2)}}
    \ge & \det \left((1-\lambda)^{n+2}M(K)\right)^{\frac{1}{n(n+2)}}
    + \det \left(\lambda^{n+2}M(L)\right)^{\frac{1}{n(n+2)}}\\
    =&(1-\lambda)\det \left(M(K)\right)^{\frac{1}{n(n+2)}}
    + \lambda\det \left(M(L)\right)^{\frac{1}{n(n+2)}}.
\end{align*}
This completes the proof of \eqref{ineq-det-BM}.

If equality holds in \eqref{ineq-det-BM}, then equality holds in Lemma~\ref{lem:determinant-transfer}.
By its equality characterization, equality also holds in the pointwise inequality, i.e.,
\[
\bigl(u^{\mathsf T} M(K_\lambda)u\bigr)^{\frac{1}{n+2}}
= (1-\lambda)\bigl(u^{\mathsf T} M(K)u\bigr)^{\frac{1}{n+2}}
+\lambda\bigl(u^{\mathsf T} M(L)u\bigr)^{\frac{1}{n+2}}
\]
for every $u\in\mathbb S^{n-1}$. The equality condition of Theorem \ref{thm:hadwiger-1} then implies that $K$ and $L$ are homothetic. 
Conversely, if $K$ and $L$ are homothetic, then the translation
invariance and homogeneity of $V_I$ give equality in \eqref{ineq-det-BM}.
This completes the proof.
\end{proof}

Hadwiger's directional inequality also yields the following matrix form of Theorem~\ref{thm:main}.

\begin{corollary}\label{cor:matrix-bm}
Let $K,L\in\cK^n$, and $0<\lambda<1$. Set $K_\lambda=(1-\lambda)K+\lambda L$. Then
\[
M(K_\lambda)\succeq
M(K)^{1/2}
\Bigl((1-\lambda)I+\lambda\bigl(M(K)^{-1/2}M(L)M(K)^{-1/2}\bigr)^{1/(n+2)} \Bigr)^{n+2}  M(K)^{1/2}.
\]
Equality holds if and only if $K$ and $L$ are homothetic. Otherwise, the difference is positive definite.
\end{corollary}

\begin{proof}
The function $F(s)=((1-\lambda)+\lambda s^{1/(n+2)})^{n+2}$ is concave on $(0,\infty)$. For $u\ne0$, spectral Jensen's inequality with the unit vector $M(K)^{1/2}u/(u^{\mathsf T}M(K)u)^{1/2}$ gives
\[
\begin{aligned}
&u^{\mathsf T}M(K)^{1/2}
 F\bigl(M(K)^{-1/2}M(L)M(K)^{-1/2}\bigr)M(K)^{1/2}u\\
&\qquad\le (u^{\mathsf T}M(K)u)
 F\left(\frac{u^{\mathsf T}M(L)u}{u^{\mathsf T}M(K)u}\right)\\
&\qquad\le u^{\mathsf T}M(K_\lambda)u .
\end{aligned}
\]
Here the last inequality is \eqref{ineq-direction-MK}.
It is strict for every $u\ne0$ unless $K$ and $L$ are homothetic.
Conversely, if $L=rK+v$ with $r>0$, then $M(L)=r^{n+2}M(K)$ and both sides of the matrix inequality equal $((1-\lambda)+\lambda r)^{n+2}M(K)$.
\end{proof}

\section{Mixed inertia volumes}
\label{sec:mixed}


\subsection{Weighted first variations}\,

For a continuous function $h:\mathbb{S}^{n-1}\to (0,\infty)$, we denote by
\[
[h] =\bigcap_{u\in \mathbb{S}^{n-1}}\{x\in\R^n:\langle x,u\rangle\leq h(u)\}
\]
the Wulff shape associated with $h$. In particular, if $\phi\in C(\mathbb{S}^{n-1})$ and $K\in\cK_o^n$, then, for all sufficiently small $|t|$,
\[
K_t=[h_K+t\phi]
\]
is well defined whenever $h_K+t\phi>0$ on $\mathbb{S}^{n-1}$.

We first record the two results of Huang-Lutwak-Yang-Zhang \cite{HLYZ16} that will be used below.
Let $K\in\cK_o^n$, and let $\rho_K$ and $\alpha_K$ denote the radial function and the radial Gauss map of $K$, respectively.
For $K_t=[h_K+t\phi]$, \cite[Lemma~4.3]{HLYZ16} yields
\begin{equation} \label{eq:HLYZ-radial-variation}
\lim_{t\to0} \frac{\log\rho_{K_t}(u)-\log\rho_K(u)}{t}
=\frac{\phi(\alpha_K(u))}{h_K(\alpha_K(u))}
\end{equation}
for $\mathcal H^{n-1}$-almost every $u\in \mathbb{S}^{n-1}$. Furthermore, \cite[Lemma~2.9]{HLYZ16}, applied with $q=n$, gives the identity
\begin{equation}
\label{eq:HLYZ-polar-identity}
\int_{\mathbb{S}^{n-1}}F(u)\rho_K(u)^n\,du
=\int_{\partial'K} F\left(\frac{x}{|x|}\right) \langle x,\nu_K(x)\rangle \,d\mathcal H^{n-1}(x),
\end{equation}
whenever the function $F$ is integrable on $\mathbb{S}^{n-1}$.

We now derive the following first variation formula for weighted integrals.

\begin{lemma} 
\label{lem:weighted-Wulff-variation}
Let $K\in\cK^n$, let $\phi\in C(\mathbb{S}^{n-1})$, and let $U$ be an open neighborhood of $K$. For sufficiently small $|t|$, define $K_t=[h_K+t\phi]$.
Then, for every $\Psi\in C(U;\R^m)$,
\begin{equation}
\label{eq:weighted-Wulff-variation}
\left.\frac{d}{dt}\right|_{t=0} \int_{K_t}\Psi(x)\,dx
= \int_{\partial'K} \Psi(x)\phi(\nu_K(x)) \,d\mathcal H^{n-1}(x).
\end{equation}
Here $\partial'K$ denotes the set of boundary points at which the
outer unit normal is unique.
\end{lemma}

\begin{proof}
It suffices to consider scalar-valued $\Psi$. Since \eqref{eq:weighted-Wulff-variation} is invariant under translations of $K_t$ and the corresponding translation of $\Psi$, without loss of generality, we may assume that $0\in\operatorname{int}K$.
Then there exists $c>0$ such that $h_K\geq c$ on $\mathbb{S}^{n-1}$.
Hence, for sufficiently small $|t|$,
\[
h_K+t\phi>0.
\]
Since $\frac{\phi}{h_K}$ is bounded, there exist constants $c_1>0$ and $t_0>0$ such that
\[
(1-c_1|t|)h_K
\leq h_K+t\phi
\leq(1+c_1|t|)h_K
\]
whenever $|t|<t_0$. By the monotonicity of Wulff shapes,
\[
(1-c_1|t|)K\subset K_t\subset(1+c_1|t|)K.
\]
Denote $\rho_t=\rho_{K_t}$ and $\rho=\rho_K$.
It follows that
\[
\left| \frac{\rho_t(u)-\rho(u)}{t} \right| \leq C
\]
for almost every $u\in S^{n-1}$ and all sufficiently small $|t|$.
By \eqref{eq:HLYZ-radial-variation}, we have
\[
\lim_{t\to0}\frac{\log\rho_t(u)-\log\rho(u)}{t}
=\frac{\phi(\alpha_K(u))}{h_K(\alpha_K(u))}
\]
for almost every $u\in \mathbb{S}^{n-1}$. Therefore,
\begin{equation}
\label{eq:rho-derivative}
\lim_{t\to0} \frac{\rho_t(u)-\rho(u)}{t}
=\rho(u) \frac{\phi(\alpha_K(u))}{h_K(\alpha_K(u))}
\end{equation}
for almost every $u\in \mathbb{S}^{n-1}$.

Using polar coordinates, we have
\[
\int_{K_t}\Psi(x)\,dx
=\int_{\mathbb{S}^{n-1}} \int_0^{\rho_t(u)} \Psi(ru)r^{n-1}\,dr\,du.
\]
The preceding bound and the continuity of $\Psi$ allow us to apply dominated convergence to the difference quotient. Hence
\begin{align*}
\left.\frac{d}{dt}\right|_{t=0} \int_{K_t}\Psi(x)\,dx
=\int_{\mathbb{S}^{n-1}} \Psi(\rho(u)u)\rho(u)^n \frac{\phi(\alpha_K(u))} {h_K(\alpha_K(u))} \,du.
\end{align*}
Applying \eqref{eq:HLYZ-polar-identity} to $F(u)=\Psi(\rho(u)u)\frac{\phi(\alpha_K(u))}{h_K(\alpha_K(u))}$, we obtain
\begin{align*}
\int_{\mathbb{S}^{n-1}} \Psi(\rho(u)u)\rho(u)^n \frac{\phi(\alpha_K(u))}{h_K(\alpha_K(u))}\,du
=\int_{\partial'K}\Psi(x)\frac{\phi(\nu_K(x))}{h_K(\nu_K(x))}\langle x,\nu_K(x)\rangle\,d\mathcal H^{n-1}(x).
\end{align*}
For $\mathcal H^{n-1}$-almost every $x\in\partial'K$, $\langle x,\nu_K(x)\rangle=h_K(\nu_K(x))$.
Consequently,
\[
\left.\frac{d}{dt}\right|_{t=0} \int_{K_t}\Psi(x)\,dx
=\int_{\partial'K} \Psi(x)\phi(\nu_K(x))\,d\mathcal H^{n-1}(x).
\]
\end{proof}

The following gives variational formulas for weighted integrals of Minkowski combinations.
\begin{corollary}
\label{cor:weighted-Minkowski-variation}
Let $K,L\in\cK^n$, and let $\Psi$ be continuous in a neighborhood of $K+tL$ for all sufficiently small $t\geq0$. Then
\begin{equation}
\label{eq:weighted-Minkowski-variation}
\left.\frac{d}{dt}\right|_{t=0^+}\int_{K+tL}\Psi(x)\,dx
=\int_{\partial'K} \Psi(x)h_L(\nu_K(x))\,d\mathcal H^{n-1}(x).
\end{equation}
\end{corollary}

\begin{proof}
For $t\geq0$, we have $h_{K+tL}=h_K+th_L$ and $K+tL=[h_K+th_L]$.
Applying Lemma~\ref{lem:weighted-Wulff-variation} with $\phi=h_L$ and taking the right derivative gives \eqref{eq:weighted-Minkowski-variation}.
\end{proof}

\begin{remark}
If $K,L\in\cK_+^n$, then the Minkowski variation in \eqref{eq:weighted-Minkowski-variation} admits a two-sided derivative.
Indeed, the positive definiteness of $\nabla^2 h_K+h_K I$ ensures that $h_K+t h_L$ remains a support function for all sufficiently small $|t|$. Thus, the variation extends to negative $t$, and the same first variation formula applies.
\end{remark}

\subsection{First variation of the centered second-moment matrix}\,

We next establish the first variation formula for the centered second-moment matrix.

\begin{lemma}
\label{lem:centered-moment-variation}
For every $K,L\in\cK^n$,
\begin{equation}
\label{eq:centered-moment-variation}
\left.\frac{d}{dt}\right|_{t=0^+} \MI(K+tL)
=\int_{\partial'K} (x-g_K)(x-g_K)^{\mathsf T} h_L(\nu_K(x)) \,d\mathcal H^{n-1}(x).
\end{equation}
\end{lemma}

\begin{proof}
Set
\[
v_t=|K+tL|,\qquad
m_t=\int_{K+tL}x\,dx,\qquad
Q_t=\int_{K+tL}xx^{\mathsf T}\,dx.
\]
By Corollary~\ref{cor:weighted-Minkowski-variation}, applied componentwise to $1$, $x$, and $xx^{\mathsf T}$, the functions $v_t$, $m_t$, and $Q_t$ have right derivatives at $t=0$. 
At $t=0$, we have
\[
v_0'= \int_{\partial'K}h_L(\nu_K)\,d\mathcal H^{n-1}(x),
\]
\[
m_0'= \int_{\partial'K}x h_L(\nu_K)\,d\mathcal H^{n-1}(x),
\]
and
\[
Q_0'= \int_{\partial'K}xx^{\mathsf T} h_L(\nu_K)\,d\mathcal H^{n-1}(x).
\]

Since
\[
g_{K+tL}=\frac{m_t}{v_t},\qquad 
\MI(K+tL)=Q_t-\frac{m_tm_t^{\mathsf T}}{v_t},
\]
the centroid is right differentiable, and the centered second-moment matrix is also right differentiable.
Thus, we obtain
\begin{align*}
\left.\frac{d}{dt}\right|_{t=0^+}\MI(K+tL)
=& Q_0' -g_K(m_0')^{\mathsf T}-m_0'g_K^{\mathsf T} +v_0'g_Kg_K^{\mathsf T}\\
=& \int_{\partial'K}(x-g_K)(x-g_K)^{\mathsf T} h_L(\nu_K(x))\,d\mathcal H^{n-1}(x).
\end{align*}
\end{proof}

By the homogeneity and translation invariance of $\MI(K)$, we obtain the following identities.

\begin{corollary}
\label{cor:euler-identities}
For every $K\in\cK^n$,
\begin{equation} \label{eq:euler-moment}
\int_{\partial'K} h_K(\nu_K(x)) (x-g_K)(x-g_K)^{\mathsf T} \,d\mathcal H^{n-1}(x)
= (n+2)\MI(K).
\end{equation}
Moreover, for every $a\in\R^n$,
\begin{equation}\label{eq:translation-moment}
\int_{\partial'K} \langle a,\nu_K(x)\rangle (x-g_K)(x-g_K)^{\mathsf T} \,d\mathcal H^{n-1}(x)
=0.
\end{equation}
\end{corollary}

\begin{proof}
For $K_t=(1+t)K$, homogeneity gives $\MI(K_t)=(1+t)^{n+2}\MI(K)$. Hence
\[
\left.\frac{d}{dt}\right|_{t=0^+}\MI(K_t)
=(n+2)\MI(K).
\]
Since $h_{K_t}-h_K=t h_K$, Lemma~\ref{lem:centered-moment-variation} yields
\eqref{eq:euler-moment}.

For $K_t=K+ta$, we have
\[
h_{K_t}-h_K=t\langle a,\cdot\rangle,
\qquad
\MI(K_t)=\MI(K).
\]
Applying the same lemma gives \eqref{eq:translation-moment}.
\end{proof}

\subsection{First mixed inertia volume and Minkowski inequality}\,

It is natural to introduce the mixed quantity associated with the inertia
volume. 

\begin{definition}
For $K,L\in\cK^n$, define the first mixed inertia volume by
\[
V_{I,1}(K,L)
=\frac1{\dI} \left.\frac{d}{dt}\right|_{t=0^+} \VI(K+tL).
\]
\end{definition}

The following proposition gives an integral representation of $V_{I,1}(K,L)$.

\begin{proposition}
\label{prop:first-variation}
For every $K,L\in\cK^n$,
\begin{align}\label{eq:first-variation}
V_{I,1}(K,L)
=\frac{\VI(K)}{n(n+2)} \int_{\partial'K} h_L(\nu_K(x))
\left\langle \MI(K)^{-1}(x-g_K),x-g_K \right\rangle \,d\mathcal H^{n-1}(x).
\end{align}
In particular,
\[
V_{I,1}(K,K)=\VI(K).
\]
\end{proposition}

\begin{proof}
Let $M_t=\MI(K+tL)$. By Lemma \ref{lem:centered-moment-variation}, its right derivative is given by
\[
M'_+(0):=\left.\frac{d}{dt}\right|_{t=0^+} M_t
=\int_{\partial'K} h_L(\nu_K(x)) (x-g_K)(x-g_K)^{\mathsf T}  \,d\mathcal H^{n-1}(x).
\]
Since $M_0=\MI(K)$ is positive definite, we have
\[
\left.\frac{d}{dt}\right|_{t=0^+}\det M_t
=\det M_0\, \tr\bigl(M_0^{-1}M_+'(0)\bigr).
\]
Therefore,
\[
\left.\frac{d}{dt}\right|_{t=0^+}\VI(K+tL)
=\frac{\VI(K)}{2} \tr\bigl(\MI(K)^{-1}M'_+(0)\bigr).
\]
By $\tr(M^{-1}zz^{\mathsf T})=z^{\mathsf T} M^{-1}z$, we obtain
\[
\left.\frac{d}{dt}\right|_{t=0^+}\VI(K+tL)
=\frac{\VI(K)}{2}\int_{\partial'K} h_L(\nu_K(x))
\left\langle \MI(K)^{-1}(x-g_K),x-g_K \right\rangle \,d\mathcal H^{n-1}(x).
\]
Dividing by $\dI=\frac{n(n+2)}{2}$ yields \eqref{eq:first-variation}.

For the special case $L=K$, it follows from \eqref{eq:euler-moment} that
\begin{align*}
&\int_{\partial'K} h_K(\nu_K(x)) 
\left\langle \MI(K)^{-1}(x-g_K),x-g_K\right\rangle\,d\mathcal H^{n-1}(x)\\
=& \tr\left(\MI(K)^{-1}(n+2)\MI(K)\right)
=n(n+2).
\end{align*}
Substitution into \eqref{eq:first-variation} gives $V_{I,1}(K,K)=\VI(K).$
\end{proof}

\begin{remark}
Formula~\eqref{eq:first-variation} suggests considering the finite Borel measure $S_I(K,\cdot)$ on $\mathbb{S}^{n-1}$ characterized by
\[
\int_{\mathbb{S}^{n-1}} f(u)\,dS_I(K,u)
=\frac{\VI(K)}{2}\int_{\partial'K} f(\nu_K(x))
\left\langle \MI(K)^{-1}(x-g_K),x-g_K \right\rangle \,d\mathcal H^{n-1}(x)
\]
for every continuous $f:\mathbb{S}^{n-1}\to\mathbb R$. Thus
\[
V_{I,1}(K,L)=\frac{1}{d_I}\int_{S^{n-1}}h_L(u)\,dS_I(K,u).
\]
We refer to $S_I(K,\cdot)$ as the inertia surface measure.
Necessary and sufficient conditions for the solvability of the associated inertia Minkowski problem,
together with the uniqueness that follows from the inequalities in this paper,
will be presented in a forthcoming paper.
\end{remark}

We now derive the corresponding Minkowski inequality from the Brunn-Minkowski inequality for the inertia volume.

\begin{theorem}
\label{thm:inertia-minkowski}
For every $K,L\in\cK^n$,
\begin{equation} \label{eq:inertia-minkowski}
V_{I,1}(K,L)
\geq \VI(K)^{1-\frac{1}{d_I}}\VI(L)^{\frac{1}{d_I}}.
\end{equation}
Equality holds if and only if $K$ and $L$ are homothetic.
\end{theorem}

\begin{proof}
By Theorem~\ref{thm:main},
\[
\VI(K+tL)^{\frac{1}{d_I}}
\geq\VI(K)^{\frac{1}{d_I}}+t\VI(L)^{\frac{1}{d_I}}.
\]
Subtracting $\VI(K)^{1/{d_I}}$, dividing by $t$, and letting $t\to0^+$, we have
\[
\left.\frac{d}{dt}\right|_{t=0^+}\VI(K+tL)^{\frac{1}{d_I}}
\geq \VI(L)^{\frac{1}{d_I}}.
\]
On the other hand,
\[
\left.\frac{d}{dt}\right|_{t=0^+}
\VI(K+tL)^{\frac{1}{d_I}}
=\VI(K)^{\frac{1}{d_I}-1}V_{I,1}(K,L).
\]
Therefore, we obtain
\[
V_{I,1}(K,L)
\geq \VI(K)^{1-\frac{1}{d_I}}\VI(L)^{\frac{1}{d_I}}.
\]

It remains to characterize equality. Suppose that equality holds in \eqref{eq:inertia-minkowski}. Set $F(t)=\VI(K+tL)^{\frac{1}{d_I}}$ for $t\geq 0$. We have
\[
    F'(0^+)=\VI(K)^{\frac{1}{d_I}-1}V_{I,1}(K,L)=\VI(L)^{\frac{1}{d_I}}.
\]
By Theorem~\ref{thm:main}, $F$ is concave on $[0,\infty)$. Then, for every $t\ge0$,
\[
F(t)\le F(0)+tF'(0^+)
=\VI(K)^{\frac{1}{d_I}} +t\VI(L)^{\frac{1}{d_I}}.
\]
Together with the preceding inequality, this gives
\[
\VI(K+tL)^{\frac{1}{d_I}}
=\VI(K)^{\frac{1}{d_I}} +t\VI(L)^{\frac{1}{d_I}},\quad t\geq0.
\]
In particular, equality holds in Theorem~\ref{thm:main} for $K$ and $L$. Hence $K$ and $L$ are homothetic.
Conversely, if $K$ and $L$ are homothetic, then equality holds in
Theorem~\ref{thm:main} for every pair $K,tL$, and consequently equality
holds in \eqref{eq:inertia-minkowski}.
\end{proof}

\subsection{Inertia surface area and isoperimetric inequality}\,

The first mixed inertia volume with the Euclidean ball as the second argument leads naturally to an inertia analogue of surface area.

\begin{definition}
The inertia surface area of $K\in\cK^n$ is defined by
\[
S_I(K)=\left.\frac{d}{dt}\right|_{t=0^+}\VI(K+tB_2^n).
\]
Equivalently,
\[
S_I(K)=d_I\,V_{I,1}(K,B_2^n).
\]
\end{definition}

Since $h_{B_2^n}\equiv1$, Proposition~\ref{prop:first-variation} immediately yields the following formula:
\begin{equation*}
S_I(K)=\frac{\VI(K)}{2}\int_{\partial'K}
\left\langle\MI(K)^{-1}(x-g_K),x-g_K\right\rangle\,d\mathcal H^{n-1}(x).
\end{equation*}
Applying the Minkowski inequality \eqref{eq:inertia-minkowski} with $L=B_2^n$, we obtain the following result.

\begin{theorem}[Inertia isoperimetric inequality]
\label{thm:inertia-isoperimetric}
For every $K\in\cK^n$,
\begin{equation*} 
S_I(K)\geq d_I \VI(B_2^n)^{\frac{1}{d_I}} \VI(K)^{1-\frac{1}{d_I}}.
\end{equation*}
Equality holds if and only if $K$ is a ball.
\end{theorem}

\section{The relation between inertia volume and classical volume}
\label{sec:affine-moment}

In this section, we study the relation between the inertia volume \(\VI(K)\) and the classical volume \(|K|\) through the isotropic constant.

For \(K\in\cK^n\), its isotropic constant $L_K$ is defined by
\begin{equation}\label{eq:isotropic-constant}
L_K^{2n}=\frac{\det \text{Cov}(K)}{|K|^2}=\frac{\det M(K)}{|K|^{n+2}}.
\end{equation}
The transformation formula for \(M(K)\) from Proposition~\ref{prop:basic-M} shows that \(L_K\) is invariant under affine transformations.

A convex body \(K\) is in isotropic position if it has volume one, centroid at the origin, and
\[
\int_K\langle x,u\rangle^2\,dx=L^2,\quad \forall u\in\mathbb{S}^{n-1}
\]
for some $L>0$. In this case $L=L_K$, and equivalently
\[
g_K=0\quad \text{and}\quad M(K)=L_K^2\text{Id}.
\]
Every convex body can be placed in isotropic position by a translation and a linear transformation. More precisely, after translating \(K\) so that \(g_K=0\), the map
\[
T_K=|K|^{-\frac{1}{n}}\det(M(K))^{\frac{1}{2n}}M(K)^{-\frac{1}{2}}
\]
satisfies $|T_KK|=1$ and $M(T_KK)=L_K^2\Id$.

The sharp lower bound for the isotropic constant is the classical affine second-moment inequality of Blaschke \cite{Blaschke1918}. See also \cites{Blaschke1917, John37, MP89}.

\begin{theorem}[\cite{Blaschke1918}]\label{thm:isotropic-lower}
For every \(K\in\cK^n\),
\begin{equation}\label{eq:isotropic-lower-bound}
L_K^2\geq \frac{1}{(n+2)\omega_n^{\frac{2}{n}}}.
\end{equation}
Equivalently,
\begin{equation}
\VI(K)
\geq (n+2)^{-\frac{n}{2}} |K|^{\frac{n+2}{2}}.
\label{eq:inertia-volume-lower-bound}
\end{equation}
Equality holds if and only if \(K\) is an ellipsoid.
\end{theorem}

Indeed, after placing \(K\) in isotropic position, one has
\[
\int_K |x|^2\,dx=nL_K^2.
\]
Among bounded domains with fixed volume, the centered Euclidean ball minimizes the polar moment of inertia. Comparing \(K\) with the ball yields \eqref{eq:isotropic-lower-bound}.
The equivalence with \eqref{eq:inertia-volume-lower-bound} follows from
\[
\VI(K)
= \omega_n\det M(K)^{\frac{1}{2}}
= \omega_n L_K^n |K|^{\frac{n+2}{2}}.
\]

We next recall the upper-bound problem. Bourgain's slicing conjecture \cites{Bourgain1986a,Bourgain1986b} asserts that
\[
L_n:=\sup\{L_K:K\in\cK^n\}
\]
is bounded by an absolute constant, independently of the dimension.
Equivalently, every convex body of volume one admits a hyperplane section of \((n-1)\)-dimensional volume bounded below by a universal positive constant. 
The conjecture has a long history and is closely connected with the slicing problem, isotropic position, and the geometry of log-concave measures; see \cite{KM22} for background.

The conjecture was recently resolved affirmatively by Klartag and Lehec \cite{KL24}. An alternative proof based on small-ball estimates for isotropic log-concave measures was subsequently given by Bizeul \cite{Bizeul2025}.

\begin{theorem}[\cites{KL24, Bizeul2025}]\label{thm:isotropic-upper}
There exists an absolute constant \(C>0\) such that for any $K\in\cK^n$
\begin{equation*}
L_K\leq C.
\end{equation*}
Equivalently,
\begin{equation*}
\VI(K) \leq\omega_n C^n |K|^{\frac{n+2}{2}}.
\end{equation*}
\end{theorem}

Theorem~\ref{thm:isotropic-upper} does not identify the optimal constant. A stronger form of the slicing conjecture asserts that the simplex maximizes the isotropic constant:
\begin{equation*}
L_K\leq L_{\Delta_n}
=\frac{(n!)^{1/n}}{(n+1)^{\frac{n+1}{2n}}\sqrt{n+2}},
\qquad \forall K\in\cK^n,
\end{equation*}
where \(\Delta_n\) denotes an \(n\)-dimensional simplex. This sharp form of the conjecture has significant consequences: Klartag \cite{Klartag18} showed that it implies the nonsymmetric Mahler conjecture.
The origin-symmetric counterpart asserts that
\begin{equation*}
L_K\leq L_{B_\infty^n}=\frac{1}{\sqrt{12}},
\qquad \forall K\in\cK_e^n.
\end{equation*}
We refer to \cites{Klartag18,Kipp25,Rad12} for further discussion.

Both sharp assertions are known in dimension two; see
\cite[Corollary~10]{Meckes2005} for the bounds and
\cite[Theorem~3.1]{Sa10} for the equality cases.
The nonsymmetric assertion follows from the planar case of Sylvester's
random simplex problem; see also \cites{CCG99, BB01}.
Indeed, for any $K\in\cK^2$,
\begin{equation}\label{eq:strong-slicing-conjecture-R2}
    L_K\leq L_{\Delta_2}=\frac{1}{108^{1/4}},
\end{equation}
with equality if and only if $K$ is a simplex. 
If in addition \(K\) is centrally-symmetric, then
\begin{equation}\label{eq:strong-symmetric-slicing-conjecture-R2}
    L_K\leq L_{B_\infty^2}=\frac{1}{\sqrt{12}}.
\end{equation}
with equality if and only if $K$ is a parallelogram.

Theorems~\ref{thm:isotropic-lower} and \ref{thm:isotropic-upper} together show that the inertia volume and the classical volume are comparable up to dimension-dependent constants. Moreover, this comparison is preserved under translations and affine transformations.

\section{A Blaschke-Santal\'o inequality for the inertia volume}
\label{sec:santalo}

Throughout this section, \(K\subset\mathbb R^n\) is an
origin-symmetric convex body. Hence \(g_K=0\), and
\[
M(K)=\int_K xx^{\mathsf T}\,dx.
\]
Recall that
\[
\PI(K)=\VI(K)\VI(K^\circ)=\omega_n^2\det\left(M(K)M(K^{\circ})\right)^{\frac{1}{2}}.
\]
In this section, we prove the sharp upper bound for \(\PI(K)\), record its matrix and determinant forms, and show that it implies the classical Blaschke-Santal\'o inequality.

\subsection{Centro-affine invariance of the inertia-volume product}\,

For convenience, set
\[
\Dtwo(K)
=\det M(K)\det M(K^\circ).
\]
Since $\VI(K)=\omega_n\det\MI(K)^{1/2}$, we have
\begin{equation}\label{eq:PI-D2}
\PI(K)
=\omega_n^2\Dtwo(K)^{\frac{1}{2}}.
\end{equation}

For any \(T\in GL(n)\), it follows from $(TK)^\circ=T^{-T}K^\circ$ that
\[
M(TK)=|\det T|\,T\MI(K)T^{\mathsf T}
\]
and
\[
\MI((TK)^\circ)=|\det T|^{-1}T^{-T}\MI(K^\circ)T^{-1}.
\]
Consequently,
\begin{equation}
\Dtwo(TK)=\Dtwo(K),
\qquad
\PI(TK)=\PI(K).
\label{eq:PI-affine-invariance}
\end{equation}
Thus, both \(\Dtwo\) and \(\PI\) are invariant under nonsingular linear transformations.

\subsection{Ball's conjecture and the trace inequality}\,

The classical Blaschke-Santal\'o inequality for origin-symmetric convex bodies states that
\[
|K|\,|K^\circ|\leq \omega_n^2,
\]
with equality if and only if \(K\) is an origin-centered ellipsoid; see, e.g., \cites{MP90, LZ97}.

In 1986, Ball conjectured the following stronger second-moment
inequality:
\[
\int_K\int_{K^\circ}\langle x,y\rangle^2\,dy\,dx
\leq
\int_{B_2^n}\int_{B_2^n}\langle x,y\rangle^2\,dy\,dx
\]
for origin-symmetric $K$, see \cites{Ball1986,Ball1988}. 
Ball proved this inequality for unconditional convex bodies. It was recently established in full generality by B\"or\"oczky, Patsalos, and Saroglou \cite{BPS26}.

For comparison, B\"or\"oczky, Patsalos, and Saroglou also prove that if \(K\) or \(K^\circ\) is isotropic, then
\[
\left(\int_K |x|^2\,dx\right)
\left(\int_{K^\circ}|x|^2\,dx\right)
\leq
\left(\int_{B_2^n}|x|^2\,dx\right)^2.
\]
This inequality requires an isotropicity assumption, and its left-hand side is not invariant under centro-affine transformations. By contrast, the trace functional below is $GL(n)$-invariant.

Mar\'in Sola \cite{MarinSola26} obtained a sharp directional second-moment inequality for $\lambda$-convex bodies and their $\lambda$-duals $K^\lambda=\bigcap_{x\in K}B(x,\lambda^{-1})$, with equality only for a Euclidean ball of radius $(2\lambda)^{-1}$. This concerns a different duality from the classical polar bodies $K^\circ$ considered here.

Define
\[
\mathcal T_2(K)
=\int_K\int_{K^\circ}\langle x,y\rangle^2\,dy\,dx.
\]
Using Fubini's theorem, we have
\begin{equation*}
\mathcal T_2(K)
=\tr\bigl(\MI(K)\MI(K^\circ)\bigr).
\end{equation*}
Moreover, for any $T\in\text{GL}(n)$
\[
\MI(TK)\MI((TK)^\circ)
=T\MI(K)\MI(K^\circ)T^{-1},
\]
and hence \(\mathcal T_2(TK)=\mathcal T_2(K)\).

\begin{theorem}[{\cite[Theorem~1.2]{BPS26}}]
\label{thm:bps}
For every \(K\in\cK_e^n\),
\begin{equation}
\mathcal T_2(K)
\leq \mathcal T_2(B_2^n).
\label{eq:bps-trace}
\end{equation}
Equality holds if and only if \(K\) is an origin-centered ellipsoid.
\end{theorem}

\subsection{A Blaschke-Santal\'o inequality for the inertia volume}\,

\begin{proof}[Proof of Theorem~\ref{thm:santalo}]
Set $A_K=\MI(K)^{1/2}\MI(K^\circ)\MI(K)^{1/2}.$
Then \(A_K\) is positive definite and
\[
\det A_K=\Dtwo(K),
\qquad
\tr A_K=\mathcal T_2(K).
\]
The arithmetic-geometric mean inequality for the eigenvalues of \(A_K\) therefore yields
\[
\Dtwo(K)^{\frac{1}{n}}
= (\det A_K)^{\frac{1}{n}}\leq \frac{1}{n}\tr A_K
=\frac{1}{n}\mathcal T_2(K).
\]
Combining this with Theorem~\ref{thm:bps}, we obtain
\[
\Dtwo(K)^{\frac{1}{n}} \leq \frac{1}{n}\mathcal T_2(B_2^n)
=\Dtwo(B_2^n)^{\frac{1}{n}}
=\left(\frac{\omega_n}{n+2}\right)^2.
\]
Using \eqref{eq:PI-D2}, it follows that
\begin{equation}\label{ineq-PI}
    \PI(K) \leq \omega_n^2 \left(\frac{\omega_n}{n+2}\right)^n
    =\PI(B_2^n).
\end{equation}
If equality holds, then equality holds in Theorem~\ref{thm:bps}, and hence \(K\) is an origin-centered ellipsoid.
Conversely, every origin-centered ellipsoid is a linear image of \(B_2^n\), so equality follows from \eqref{eq:PI-affine-invariance}.
\end{proof}



After a linear normalization, the directional inequality of B\"or\"oczky, Patsalos and Saroglou \cite[Theorem~1.3]{BPS26} also yields the following matrix form of Theorem~\ref{thm:santalo}.

\begin{corollary}\label{cor:matrix-santalo}
For every $K\in\cK_e^n$,
\[
M(K^\circ)\preceq \left(\frac{\omega_n}{n+2}\right)^2M(K)^{-1}.
\]
Equality holds if and only if $K$ is an origin-centered ellipsoid. Otherwise, the difference is positive definite.
\end{corollary}



\section{The matrix Mahler conjecture}
\label{sec:mahler}

In this section, we assume that $K\in\cK_e^n$. Unlike the Santal\'o-type upper inequality, the expected sharp lower inequality is open in general.

\subsection{The matrix conjecture and its equivalent forms}\,
\label{subsec:matrix-mahler-conjecture}

Define
$$\Delta_n(K)=M(K^\circ)-c_nM(K)^{-1}.$$
Since $(TK)^\circ=T^{-\mathsf T}K^\circ$ and $M(TK)=|\det T|\,TM(K)T^{\mathsf T}$, we have
\[
M((TK)^\circ)
=
|\det T|^{-1}
T^{-\mathsf T}M(K^\circ)T^{-1}.
\]
Then
\begin{equation}\label{eq:delta-covariance}
\Delta_n(TK)
=|\det T|^{-1}T^{-\mathsf T}\Delta_n(K)T^{-1}.
\end{equation}
Consequently, positive semidefiniteness, positive definiteness, and full matrix equality in \eqref{eq:matrix-mahler} are preserved by nonsingular linear transformations.

The matrix conjecture is also invariant under polarity. Indeed, inversion reverses the Loewner order on positive-definite matrices, then
\[
M(K^\circ)\succeq c_nM(K)^{-1}
\quad\Longleftrightarrow\quad
M(K)\succeq c_nM(K^\circ)^{-1}.
\]

For $K\in\cK_e^n$ and $\xi\in\mathbb R^n$, we set
$$m_K(\xi)=\int_K\langle x,\xi\rangle^2\,dx=\xi^{\mathsf T}M(K)\xi.$$

\begin{proposition}
\label{prop:equivalent}
For $K\in\cK_e^n$, the following statements are equivalent:
\begin{enumerate}[label=\textup{(\roman*)}]
\item $M(K^\circ)\succeq c_nM(K)^{-1}$;
\item $M(K)^{1/2}M(K^\circ)M(K)^{1/2}\succeq c_n\Id$;
\item for every $\xi,\eta\in\mathbb R^n$,
\begin{equation}
\label{eq:directional}
m_K(\xi)m_{K^\circ}(\eta)\geq c_n\langle\xi,\eta\rangle^2;
\end{equation}
\item the inertia ellipsoids satisfy
\begin{equation}
\label{eq:ellipsoid-inclusion}
\sqrt{c_n}\,\EI(K)^\circ\subseteq\EI(K^\circ).
\end{equation}
\end{enumerate}
\end{proposition}

\begin{proof}
The equivalence of \textup{(i)} and \textup{(ii)} follows by congruence.
Assuming \textup{(i)}, using the Cauchy-Schwarz inequality, we get
\[
(\xi^{\mathsf T}M(K)\xi)(\eta^{\mathsf T}M(K^\circ)\eta)
\geq c_n(\xi^{\mathsf T}M(K)\xi)(\eta^{\mathsf T}M(K)^{-1}\eta)
\geq c_n\langle\xi,\eta\rangle^2.
\]
Conversely, for $\eta\neq0$, insert $\xi=M(K)^{-1}\eta$ into \textup{(iii)} and divide by $\eta^{\mathsf T}M(K)^{-1}\eta>0$. This gives \textup{(i)}.

The ellipsoid $\EI(K)^\circ$ has shape matrix $M(K)^{-1}$, whereas $\EI(K^\circ)$ has shape matrix $M(K^\circ)$. Comparison of their support functions proves the equivalence of \textup{(i)} and \textup{(iv)}.
\end{proof}

\begin{remark}
If full matrix equality holds, then for nonzero $\xi,\eta$ equality in \eqref{eq:directional} holds if and only if $\xi$ is proportional to $M(K)^{-1}\eta$. Thus, full matrix equality does not mean equality for every pair of directions.
\end{remark}

\subsection{Trace and determinant consequences}\,
\label{subsec:matrix-scalar-consequences}

Let us first provide the scalar consequences of the matrix inequality.

\begin{proposition}
\label{prop:scalar-consequences}
Let $K\in\cK_e^n$ satisfy $M(K^\circ)\succeq c_nM(K)^{-1}$. Then
\begin{equation}
\label{eq:trace-lower}
\mathcal T_2(K)=\tr (M(K) M(K^\circ))
=\int_K\int_{K^\circ}\langle x,y\rangle^2\,dy\,dx \geq nc_n
\end{equation}
and
\begin{equation}
\label{eq:determinant-lower}
\det M(K)\det M(K^\circ)\geq c_n^n,\quad\text{equivalently},\quad \PI(K)\geq\omega_n^2c_n^{\frac{n}{2}}.
\end{equation}
Equality in either inequality holds if and only if $M(K^\circ)=c_nM(K)^{-1}$.
\end{proposition}

\begin{proof}
Fubini's theorem gives
\[
\int_K\int_{K^\circ}\langle x,y\rangle^2\,dy\,dx
=\int_K\int_{K^\circ}\tr(xx^{\mathsf T}yy^{\mathsf T})\,dy\,dx
=\tr\bigl(M(K)M(K^\circ)\bigr).
\]
Set $A_K=M(K)^{1/2}M(K^\circ)M(K)^{1/2}$. Then
\[
\tr A_K=\mathcal T_2(K),\qquad \det A_K=\det M(K)\det M(K^\circ).
\]
The hypothesis is equivalent to $A_K\succeq c_n\Id$. Every eigenvalue of $A_K$ is therefore at least $c_n$, proving both lower bounds.

If equality holds in the trace bound, the positive-semidefinite $A_K-c_n\Id$ has trace zero and hence vanishes. If equality holds in the determinant bound, the product of the eigenvalues is $c_n^n$, then all  eigenvalues must equal $c_n$. The converse is immediate.
\end{proof}



For every $K\in\cK_e^n$, the arithmetic-geometric mean inequality gives
\begin{equation}
\label{eq:trace-det-amgm}
\mathcal T_2(K)\geq n\bigl(\det M(K)\det M(K^\circ)\bigr)^{1/n}.
\end{equation}
Consequently, the lower bounds form the hierarchy
\[
M(K^\circ)\succeq c_n M(K)^{-1}
\quad\Longrightarrow\quad
\det M(K)\det M(K^\circ)\ge c_n^n
\quad\Longrightarrow\quad
\mathcal T_2(K)\ge n c_n.
\]
In particular, the trace lower bound also follows from the determinant conjecture alone.

By directly taking traces in the matrix lower bound, and using the Cauchy-Schwarz inequality, we obtain

\begin{proposition}
\label{prop:polar-moments}
Suppose that $K\in\cK_e^n$ satisfies the matrix inertia Mahler inequality. Then 
$$\tr M(K^\circ)\geq c_n\tr M(K)^{-1},$$
and
\begin{equation}
\label{eq:polar-moment-product}
\left(\int_K|x|^2\,dx\right)\left(\int_{K^\circ}|y|^2\,dy\right)\geq n^2c_n.
\end{equation}
Equality in \eqref{eq:polar-moment-product} holds if and only if $M(K^\circ)=c_nM(K)^{-1}$ and $M(K)=\alpha\Id$ for some $\alpha>0$.
\end{proposition}



\subsection{Sharp examples and Hanner polytopes}\,
\label{sec:hanner}

Equality in Conjecture~\ref{conj:matrix-mahler} is already attained by the cube and the cross-polytope.

\begin{lemma}
\label{lem:cube-crosspolytope}
For every $n\geq1$,
\[
M(B_\infty^n)=\frac{2^n}{3}\Id,
\qquad
M(B_1^n)=\frac{2^{n+1}}{(n+2)!}\Id.
\]
Consequently, $M(B_1^n)=c_nM(B_\infty^n)^{-1}$.
\end{lemma}

\begin{proof}
Coordinate reflections cancel the mixed moments, and permutation symmetry makes the diagonal moments equal. For the cube, $\int_{B_\infty^n}x_1^2\,dx=\frac{2^n}{3}$.
The positive-orthant part of the cross-polytope is the standard simplex
\[
\Delta_n=\left\{x_i\geq0:\sum_{i=1}^n x_i\leq1\right\}.
\]
The integral of $x_1^2$ over this simplex is $2/(n+2)!$. Summing over the $2^n$ orthants gives the result.
\end{proof}


Let $E\in\cK_e^k$ and $F\in\cK_e^\ell$ lie in complementary coordinate subspaces, and set $n=k+\ell$. Write $E\oplus_\infty F=E\times F$ and $E\oplus_1F=\conv\bigl((E\times\{0\})\cup(\{0\}\times F)\bigr)$.

\begin{lemma}
\label{lem:sum-moments}
The polar identities are
\[
(E\oplus_\infty F)^\circ=E^\circ\oplus_1F^\circ,
\qquad
(E\oplus_1F)^\circ=E^\circ\oplus_\infty F^\circ.
\]
Moreover,
\[
|E\oplus_\infty F|=|E|\,|F|,
\qquad
M(E\oplus_\infty F)=
\begin{pmatrix}
|F|M(E)&0\\
0&|E|M(F)
\end{pmatrix},
\]
and
\[
|E\oplus_1F|=\frac{k!\ell!}{n!}|E|\,|F|,
\]
\begin{equation}
\label{eq:l1-moment}
M(E\oplus_1F)=
\begin{pmatrix}
\displaystyle |F|\frac{(k+2)!\ell!}{(n+2)!}M(E)&0\\[7pt]
0&\displaystyle |E|\frac{k!(\ell+2)!}{(n+2)!}M(F)
\end{pmatrix}.
\end{equation}
\end{lemma}

\begin{proof}
The polar identities follow from the corresponding gauge and support-function formulas. The product formulas follow from Fubini's theorem.

For the $\ell_1$-sum, write
\[
E\oplus_1F=\{(x,y):\|x\|_E+\|y\|_F\leq1\}.
\]
The $y$-section at $x\in E$ is $(1-\|x\|_E)F$. Radial integration gives
\[
\int_E\varphi(\|x\|_E)\,dx=k|E|\int_0^1r^{k-1}\varphi(r)\,dr
\]
and
\[
\int_Exx^{\mathsf T}\varphi(\|x\|_E)\,dx=(k+2)M(E)\int_0^1r^{k+1}\varphi(r)\,dr.
\]
Apply these formulas with $\varphi(r)=(1-r)^\ell$ and evaluate the beta integrals. The other diagonal block follows by interchanging $E$ and $F$. The mixed blocks vanish under $(x,y)\longmapsto(-x,y)$.
\end{proof}

Therefore, we conclude

\begin{theorem}
\label{thm:hanner}
Every $n$-dimensional coordinate Hanner polytope $H$ satisfies
\begin{equation}
\label{eq:hanner-identities}
M(H^\circ)=c_nM(H)^{-1},
\qquad
P(H)=\frac{4^n}{n!}.
\end{equation}
Consequently, 
\[\mathcal T_2(H)=nc_n,\quad \det M(H)\det M(H^\circ)=c_n^n,\quad\text{and}\quad \PI(H)=\omega_n^2c_n^{\frac{n}{2} }.\]
All these identities hold for every linear image of $H$.
\end{theorem}

\begin{proof}
We argue by induction on dimension. For $I=[-a,a]$,
\[
M(I)=\frac{2a^3}{3},
\qquad
M(I^\circ)=\frac{2a^{-3}}{3},
\qquad
|I|\,|I^\circ|=4.
\]
Since $c_1=4/9$, the result holds in dimension one.

The assertions are invariant under polarity, so it suffices to consider $H=E\oplus_\infty F$, where $E$ and $F$ have dimensions $k$ and $\ell$, respectively, and $n=k+\ell$. By Lemma~\ref{lem:sum-moments},
\[
P(H)=P(E)P(F)\frac{k!\ell!}{n!}=\frac{4^n}{n!}.
\]
Put $\alpha=\frac{(k+2)!\ell!}{(n+2)!}$ and $\beta=\frac{k!(\ell+2)!}{(n+2)!}$.
The upper-left block of $M(H^\circ)$ is $|F^\circ|\alpha M(E^\circ)=|F^\circ|\alpha c_kM(E)^{-1}$.
The corresponding block of $M(H)^{-1}$ is $|F|^{-1}M(E)^{-1}$. Since
\[
P(F)\alpha c_k
=\frac{4^\ell}{\ell!}\frac{(k+2)!\ell!}{(n+2)!}\frac{2^{2k+1}}{3(k+2)!}
=c_n,
\]
these blocks satisfy the desired identity. Similarly, $P(E)\beta c_\ell=c_n$,
which gives the identity for the lower-right blocks. Therefore
\[
M(H^\circ)=c_nM(H)^{-1}.
\]
The trace and determinant identities follow. Linear covariance extends the conclusions to every linear image of $H$.
\end{proof}


\section{The planar case}
\label{sec:planar}

In this section, let $K\in\cK_e^2$. By Proposition~\ref{prop:equivalent}, it suffices to prove
\begin{equation}
\label{eq:planar-directional}
m_K(\xi)m_{K^\circ}(\eta)
\geq\frac49\langle\xi,\eta\rangle^2.
\end{equation}
We also prove that equality with $\langle\xi,\eta\rangle\neq0$ forces $K$ to be a parallelogram.

\subsection{A minimizing directional product}\,

For $\langle\xi,\eta\rangle=1$, define
$$F(K,\xi,\eta)=m_K(\xi)m_{K^\circ}(\eta).$$
The action 
$$(K,\xi,\eta)\longmapsto(TK,T^{-T}\xi,T\eta),\quad T\in GL(2),$$
preserves both the pairing and $F$. 
The reciprocal rescaling 
$$(\xi,\eta)\longmapsto(r\xi,r^{-1}\eta),\quad r\neq0,$$
also preserves the pairing and $F$.

\begin{lemma}
\label{lem:planar-minimum}
The infimum of $F$ over all $K\in\cK_e^2$ and all pairs satisfying $\langle\xi,\eta\rangle=1$ is attained. Every minimizing triple can be linearly transformed so that $\xi=\eta=e_2$.
\end{lemma}

\begin{proof}
Choose $p,q\in K$ maximizing $|\det(p,q)|$, and apply a linear map sending $p,q$ to $e_1,e_2$. Maximality gives
\begin{equation}
\label{eq:planar-compact-class}
\conv\{\pm e_1,\pm e_2\}
\subseteq K\subseteq[-1,1]^2.
\end{equation}
The two bounding bodies are polar to one another, so the same inclusions hold for $K^\circ$.

The class in \eqref{eq:planar-compact-class} is Hausdorff compact by the Blaschke selection theorem. Both moment matrices have a common positive lower eigenvalue bound throughout this class. Rescale each direction pair so that $|\xi|=1$. Along a minimizing sequence with bounded $F$, the lower eigenvalue bound gives a uniform bound on $|\eta|$. After passing to a subsequence, the bodies and both directions converge.

Polarity is continuous on this class. The moment matrices are also continuous under Hausdorff convergence: all bodies lie in a fixed bounded set, their indicators converge away from the limiting boundary, and that boundary has Lebesgue measure zero. The limiting pairing remains one. Thus the infimum is attained.

Finally, choose a nonzero $v$ with $\langle\xi,v\rangle=0$. The vectors $v,\eta$ are linearly independent. Let $T$ send them to $e_1,e_2$. Then $T\eta=e_2$ and $T^{-T}\xi=e_2$.
\end{proof}

Write $m(K)=m_K(e_2)$.
A minimizing triple normalized as in Lemma~\ref{lem:planar-minimum} gives a global minimizer of $m(K)m(K^\circ)$ among bodies with fixed direction $e_2$.

\subsection{Horizontal variations}\,

Let $[-a,a]$, $a>0$, be the vertical projection of $K$. Its right endpoint function $f$ represents $K$ as
\begin{equation}
\label{eq:planar-fibers}
K=
\{(x,y):|y|\leq a,\ -f(-y)\leq x\leq f(y)\}.
\end{equation}
The function $f$ is concave and continuous on $[-a,a]$. Endpoint continuity follows from compactness and concavity. The width $w(y)=f(y)+f(-y)$
is even, nonnegative, and concave, with $w(0)>0$.

For $\psi\in C([-a,a])$, set $f_t=f+t\psi$ and define $K_t$ by \eqref{eq:planar-fibers} with $f_t$ in place of $f$. We call $\psi$ \textit{admissible} if, for all sufficiently small $|t|$, the function $f_t$ is concave and $f_t(y)+f_t(-y)\geq0$. Then $K_t\in\cK_e^2$ and $K_t\to K$ in Hausdorff distance. We have
\begin{equation}
\label{eq:primal-affine}
m(K_t)
=
2\int_{-a}^ay^2f_t(y)\,dy
=
m(K)+2t\int_{-a}^ay^2\psi(y)\,dy.
\end{equation}

\begin{lemma}
\label{lem:variation-dimension}
If $K$ is not a parallelogram, the admissible variations contain a real vector space of dimension at least three.
\end{lemma}

\begin{proof}
Let $\mu=-f''$ be the nonnegative distributional second-derivative measure on $(-a,a)$. For a nonzero finite measure $\nu\leq\mu$ supported in a compact subinterval, define $\psi_\nu(y)=\int(y-r)_+\,d\nu(r)$.
Then $\psi_\nu''=\nu$ in the distributional sense. Every linear combination of finitely many such potentials and affine functions has second derivative bounded in absolute value by a multiple of $\mu$. Hence $f+t\psi$ remains concave for sufficiently small $|t|$.

Suppose first that $w(a)>0$. The endpoint widths remain positive for small $|t|$, and concavity guarantees nonnegative width throughout the interval. If $\mu=0$, then $f$ is affine and $K$ is a parallelogram. Otherwise the two affine modes and one potential $\psi_\nu$ give three independent admissible variations.

Suppose next that $w(a)=0$. Impose the linear condition $\psi(a)+\psi(-a)=0$.
It preserves both endpoint widths. Concavity again gives nonnegative width throughout the interval.

The measure $\mu$ cannot vanish, since otherwise $w$ would be constant and identically zero. If $\mu$ is supported at a single interior point $r$, then $f$ is affine on $[-a,r]$ and on $[r,a]$. Since $w(a)=0$, the boundary of $K$ consists of the four line segments joining, in cyclic order, $(-f(a),-a)$, $(f(r),r)$, $(f(a),a)$ and $(-f(r),-r)$. Thus $K$ is a centrally symmetric quadrilateral, hence a parallelogram.

In every remaining case, choose nonzero restrictions $\nu_1,\nu_2$ of $\mu$ supported in disjoint compact subintervals. Their potentials are independent modulo affine functions, as follows by taking second derivatives. Together with the two affine modes they span a four-dimensional space. The endpoint condition reduces its dimension by at most one.
\end{proof}

\subsection{The polar moment}\,

Set
\[
H_t(s)=h_{K_t}(1,s)=\max_{-a\leq y\leq a} \{f(y)+t\psi(y)+sy\},
\qquad s\in\R.
\]
This function is jointly convex in $(t,s)$.

Parametrize the half-plane with positive first coordinate by $(r,rs)$. The Jacobian is $r$, and the polar condition is $0\leq r\leq H_t(s)^{-1}$. Central symmetry therefore gives
\begin{equation}
\label{eq:polar-half-lines}
m(K_t^\circ)
=
\frac12\bigl(J_+(t)+J_-(t)\bigr),
\qquad
J_\sigma(t)
=
\int_0^\infty s^2H_t(\sigma s)^{-4}\,ds,
\end{equation}
where $\sigma\in\{+1,-1\}$.

For almost every $s$, the function $H_0$ is differentiable and the maximizing point $y_s$ is unique. The extremal slopes of $H_0$ are the extremal maximizers in its defining formula. Comparing maxima at nearby parameter values gives
\[
\dot H(s)
:=
\left.\frac{d}{dt}\right|_{t=0}H_t(s)
=\psi(y_s)\quad\text{for almost every }s.
\]

There are constants $c,C>0$ such that 
$$c(1+|s|)\leq H_t(s)\leq C(1+|s|)$$
for all sufficiently small $|t|$. Indeed, $K$ contains a disk about the origin, and $|H_t(s)-H_0(s)|\leq |t|\|\psi\|_\infty$.
Dominated convergence gives
\begin{equation}
\label{eq:polar-first-variation}
J_\sigma'(0)
=-4\int_0^\infty s^2H_0(\sigma s)^{-5}\psi(y_{\sigma s})\,ds.
\end{equation}
In particular, the derivative is linear in $\psi$.

\begin{lemma}
\label{lem:half-line-descent}
Fix $\sigma\in\{+1,-1\}$. If $J_\sigma'(0)=0$, then $J_\sigma(t)\leq J_\sigma(0)$ for all sufficiently small $|t|$. If $\dot H(\sigma s)$ is nonzero on a set of positive measure in $(0,\infty)$, the inequality is strict for every sufficiently small nonzero $t$.
\end{lemma}

\begin{proof}
Write $g_t(s)=H_t(\sigma s),$ $g=g_0$, and $\dot g(s)=\dot H(\sigma s)$. Define
\[
\rho(s)=s^2g(s)^{-4},
\qquad
\dot\rho(s)=-4\rho(s)\frac{\dot g(s)}{g(s)}.
\]
The hypothesis gives $\int_0^\infty\dot\rho(s)\,ds=0$.
Put
\[
V(s)=-\frac1{\rho(s)}\int_0^s\dot\rho(r)\,dr.
\]

Near zero, $\rho(s)$ is comparable to $s^2$ and $\dot\rho(s)=O(s^2)$, so $V(s)=O(s)$. Near infinity, $\rho(s)$ is comparable to $s^{-2}$ and $\dot\rho(s)=O(s^{-3})$. Using the vanishing total integral to write the numerator as a tail gives $V(s)=O(1)$.

The identity $(\rho V)'=-\dot\rho$ yields
\begin{equation}
\label{eq:transport-identity}
\frac{2V(s)}s+V'(s)
=
4\frac{\dot g(s)+g'(s)V(s)}{g(s)}
\quad\text{for almost every }s.
\end{equation}
The functions $g'$ and $\dot g$ are bounded, and $g(s)\geq c(1+s)$. The preceding bounds imply that $V'$ is bounded. Thus $V$ extends to a Lipschitz function on $[0,\infty)$ with $V(0)=0$. For sufficiently small $|t|$, the map $s\longmapsto s+tV(s)$ is an increasing bi-Lipschitz bijection of $[0,\infty)$.

For almost every $s$, test the maximizer at $(0,\sigma s)$ in the definition of $H_t(\sigma(s+tV(s)))$. This gives
\[
g_t(s+tV(s))
\geq g(s)+t\bigl(\dot g(s)+g'(s)V(s)\bigr).
\]
Denote
\[
A=\frac Vs,\qquad
B=V',\qquad
C=\frac{\dot g+g'V}{g}.
\]
These functions are bounded. Changing variables and using the preceding lower bound gives
\begin{equation}
\label{eq:transport-bound}
J_\sigma(t)
\leq \int_0^\infty \rho(s) \frac{(1+tA)^2(1+tB)}{(1+tC)^4}\,ds.
\end{equation}
All factors are positive for sufficiently small $|t|$.

By \eqref{eq:transport-identity}, $4C=2A+B$. The arithmetic-geometric mean inequality gives
\[
1+tC
= \frac{(1+tA)+(1+tA)+(1+tB)+1}{4}
\geq \bigl((1+tA)^2(1+tB)\bigr)^{1/4}.
\]
Thus, the integrand in \eqref{eq:transport-bound} is at most $\rho(s)$.

For $t\neq0$, this arithmetic-geometric mean inequality is strict wherever $A$ or $B$ is nonzero. If $\dot g$ is nonzero on a set of positive measure, then $(\rho V)'=-\dot\rho$ implies that $V$ is not identically zero. By continuity, $A=V/s$ is nonzero on an interval of positive $\rho$-measure. Integration gives the strict conclusion.
\end{proof}

\begin{lemma}
\label{lem:detection}
If $\psi$ is admissible and $\dot H=0$ almost everywhere on $\R$, then $\psi=0$ on $[-a,a]$.
\end{lemma}

\begin{proof}
Let $E$ be the full-measure set on which $H_0$ is differentiable and $\psi(y_s)=0$. Fix $s_0\in\R$. The maximizers of $f(y)+s_0y$ form a closed interval $[y_-,y_+]$, possibly a point. Its endpoints are the left and right derivatives of $H_0$ at $s_0$.

Let $s$ tend to $s_0$ from either side through $E$. By convexity of $H_0$, the corresponding maximizers converge to $y_-$ and $y_+$. Continuity of $\psi$ gives
\[
\psi(y_-)=\psi(y_+)=0.
\]
On $[y_-,y_+]$, the function $f$ is affine. Since $f+t\psi$ is concave for both signs of small $t$, the function $\psi$ is affine there. It therefore vanishes on the whole maximizing interval.

Every point of $(-a,a)$ is a maximizer for some finite $s_0$, by the supporting-line property of a concave function. Continuity supplies the endpoints.
\end{proof}

\subsection{Proof of the planar theorem}\,

\begin{proof}[Proof of Theorem~\ref{thm:planar}]
By Lemma~\ref{lem:planar-minimum}, we may take a minimizing triple with $\xi=\eta=e_2$. Suppose that its body $K$ is not a parallelogram.

In the vector space supplied by Lemma~\ref{lem:variation-dimension}, impose $\left.\frac{d}{dt}\right|_{t=0}m(K_t)=0$ and $J_+'(0)=0$.
These are two homogeneous linear conditions by \eqref{eq:primal-affine} and \eqref{eq:polar-first-variation}. Hence a nonzero admissible $\psi$ satisfies both.

Since $K$ is a minimizer and the variation is two-sided, the first derivative of $m(K_t)m(K_t^\circ)$ vanishes at zero. Using \eqref{eq:polar-half-lines} and $m(K)>0$, we obtain $J_-'(0)=0$. Moreover, \eqref{eq:primal-affine} gives $m(K_t)=m(K)$ throughout the variation.

Lemma~\ref{lem:detection} implies that $\dot H$ is nonzero on a set of positive measure in at least one half-line. Lemma~\ref{lem:half-line-descent} makes the corresponding $J_\sigma$ strictly smaller for small nonzero $t$, while the other is nonincreasing. Thus $m(K_t^\circ)<m(K^\circ)$, contradicting minimality. Every minimizing body is therefore a parallelogram.

For $Q=[-1,1]^2$, Lemma~\ref{lem:cube-crosspolytope} gives $M(Q)=\frac43\Id$ and $M(Q^\circ)=\frac13\Id$.
Every origin-symmetric parallelogram is a linear image of $Q$. By invariance of the triple, its directional product with pairing one becomes $\frac49|\xi'|^2|\eta'|^2$, where $\langle\xi',\eta'\rangle=1$, in square coordinates. The minimum is $4/9$, attained, for example, at $\xi'=\eta'=e_2$. Hence the global minimum is $4/9$, and only parallelograms can attain it.

Rescaling a direction proves \eqref{eq:planar-directional} for every nonzero pairing. For zero pairing the inequality is immediate. If $K$ is not a parallelogram, the inequality is strict whenever the pairing is nonzero, since equality would give a minimizing triple.

Now fix $\eta\neq0$ and set $\xi=M(K)^{-1}\eta$. The pairing is positive, and \eqref{eq:planar-directional} gives
\[
\eta^TM(K^\circ)\eta
\geq
\frac49\eta^TM(K)^{-1}\eta.
\]
For a nonparallelogram, this inequality is strict for every $\eta\neq0$. For a parallelogram, full matrix equality follows from the square computation and linear covariance.

The trace and determinant assertions, together with their equality conditions, now follow from Proposition~\ref{prop:scalar-consequences}.
\end{proof}

Corollary~\ref{cor:planar-PI} follows immediately by taking the square root of the determinant inequality and multiplying by $\pi^2$.

\section{The unconditional case}
\label{sec:unconditional}

For an unconditional $K\in\cK^n$, define $\mu_i(K)=\int_Kx_i^2\,dx$.
Coordinate reflections cancel all mixed moments, so
\begin{equation}
\label{eq:unconditional-diagonal}
M(K)=\diag(\mu_1(K),\ldots,\mu_n(K)).
\end{equation}
The same formula holds for $K^\circ$.

We use the classical unconditional volume theorem.

\begin{theorem}[\cites{SR81,Mey86,Rei87}]
\label{thm:unconditional-volume}
If $C\subset\R^d$ is an unconditional convex body, then
\[
|C|\,|C^\circ|\geq\frac{4^d}{d!}.
\]
Equality holds if and only if $C$ is a coordinate Hanner polytope.
\end{theorem}

\subsection{The coordinate block-lift}\,

Fix a coordinate $i$ and write $x=(\widehat x,t)\in\R^{n-1}\times\R$,
where $t$ is the $i$-th coordinate. Let $D$ be the projection of $K$ onto the other coordinates. The nonempty fibers of $K$ are $[-a(\widehat x),a(\widehat x)]$ for $\widehat x\in D$.
The function $a$ is nonnegative and concave on $D$. Fubini's theorem gives
\begin{equation}
\label{eq:coordinate-fubini}
\mu_i(K)=\frac23\int_Da(\widehat x)^3\,d\widehat x.
\end{equation}

Define
\begin{equation}
\label{eq:block-lift}
\mathcal L_i(K)
=\left\{(\widehat x,z)\in\R^{n-1}\times\R^3:(\widehat x,\|z\|_\infty)\in K\right\}.
\end{equation}

\begin{lemma}
\label{lem:block-lift}
The set $\mathcal L_i(K)$ is an unconditional convex body in $\R^{n+2}$. Moreover,
\begin{align}
|\mathcal L_i(K)|
&=12\mu_i(K),\label{eq:lift-volume}\\
\mathcal L_i(K)^\circ
&=\left\{(\widehat y,w):(\widehat y,\|w\|_1)\in K^\circ
\right\},\label{eq:lift-polar}\\
|\mathcal L_i(K)^\circ|
&=2\mu_i(K^\circ).\label{eq:lift-polar-volume}
\end{align}
\end{lemma}

\begin{proof}
The fibers of the lift are $a(\widehat x)B_\infty^3$. Its convexity follows from concavity of $a$ and the triangle inequality for $\|\cdot\|_\infty$. Compactness, nonempty interior, and unconditionality follow from the corresponding properties of $K$. Since $|B_\infty^3|=8$,
\[
|\mathcal L_i(K)|
=8\int_Da(\widehat x)^3\,d\widehat x
=12\mu_i(K).
\]

For $(\widehat y,w)\in\R^{n-1}\times\R^3$, we have
\[
\begin{aligned}
h_{\mathcal L_i(K)}(\widehat y,w)
&= \sup_{\widehat x\in D} \bigl(\langle\widehat x,\widehat y\rangle+a(\widehat x)\|w\|_1\bigr)
= h_K(\widehat y,\|w\|_1).
\end{aligned}
\]
Here we used the duality between the cube and the cross-polytope. This proves \eqref{eq:lift-polar}.

The fibers of the polar lift are scaled copies of $B_1^3$, whose volume is $4/3$. Applying \eqref{eq:coordinate-fubini} to $K^\circ$ gives
\[
|\mathcal L_i(K)^\circ|
=\frac43\cdot\frac32\mu_i(K^\circ)
=2\mu_i(K^\circ).
\]
We compelte the proof.
\end{proof}

\begin{remark}
The three-dimensional cube in \eqref{eq:block-lift} may be replaced by any $A\in\cK_e^3$. Define
\[
\mathcal L_{A,i}(K)
=\{(\widehat x,z):(\widehat x,\|z\|_A)\in K\}.
\]
Then
\[
|\mathcal L_{A,i}(K)|
=\frac{3}{2}|A|\mu_i(K),
\qquad
\mathcal L_{A,i}(K)^\circ
=\mathcal L_{A^\circ,i}(K^\circ),
\]
and therefore
\[
P(\mathcal L_{A,i}(K))
=\frac{9}{4}P(A)\mu_i(K)\mu_i(K^\circ).
\]
The cube choice makes the lift unconditional and gives the exact constant needed below.
\end{remark}

\subsection{The matrix inequality and equality cases}\,

The following fact about coordinate sections will be used to identify the equality cases.

\begin{lemma}
\label{lem:hanner-section}
For every coordinate subspace $U$, every positive-dimensional section $H\cap U$ of a coordinate Hanner polytope $H$ is a coordinate Hanner polytope in $U$.
\end{lemma}

\begin{proof}
Proceed by induction on the recursive construction. Intersecting with a coordinate subspace commutes with Cartesian products. For an $\ell_1$-sum, the gauge is the sum of the two gauges. Restricting to a coordinate subspace gives the $\ell_1$-sum of the corresponding intersections with that subspace, with a zero-dimensional factor omitted when necessary. The interval case starts the induction.
\end{proof}

\begin{proof}[Proof of Theorem~\ref{thm:unconditional-matrix}]
First assume that $K$ is unconditional in its given coordinates. Apply Theorem~\ref{thm:unconditional-volume} to $C_i=\mathcal L_i(K)$ in dimension $n+2$. Lemma~\ref{lem:block-lift} gives
\[
24\mu_i(K)\mu_i(K^\circ)
=|C_i|\,|C_i^\circ|\geq \frac{4^{n+2}}{(n+2)!}.
\]
Thus
\begin{equation}
\label{eq:coordinate-mahler}
\mu_i(K)\mu_i(K^\circ)\geq c_n,
\qquad i=1,\ldots,n.
\end{equation}
By \eqref{eq:unconditional-diagonal},
\[
M(K^\circ)-c_nM(K)^{-1}
=\diag\left(\mu_i(K^\circ)-\frac{c_n}{\mu_i(K)}\right)_{i=1}^n
\succeq 0.
\]

Suppose equality holds in \eqref{eq:coordinate-mahler} for even one coordinate $i$. Then $C_i$ is a coordinate Hanner polytope by Theorem~\ref{thm:unconditional-volume}. Its coordinate section $z_2=z_3=0$ is $\{(\widehat x,(t,0,0)):(\widehat x,|t|)\in K\}$.
By unconditionality, this is a coordinate copy of $K$. Lemma~\ref{lem:hanner-section} implies that $K$ is a coordinate Hanner polytope.

Conversely, Theorem~\ref{thm:hanner} gives full matrix equality for every coordinate Hanner polytope. If $K$ is not a coordinate Hanner polytope, every inequality in \eqref{eq:coordinate-mahler} is strict. Hence the matrix difference is positive definite.

Finally, \eqref{eq:delta-covariance} extends these conclusions to arbitrary nonsingular linear images of unconditional bodies. Proposition~\ref{prop:scalar-consequences} gives the trace and determinant conclusions and their equality conditions.
\end{proof}

Corollary~\ref{cor:unconditional-PI} follows immediately from the determinant inequality.

\begin{remark}
The proof gives more than the classification of full matrix equality. Within the unconditional linear-image class, $\ker\Delta_n(K)\neq\{0\}$ already forces $\Delta_n(K)=0$ and forces $K$ to be a linear image of a Hanner polytope. Theorem~\ref{thm:planar} gives the analogous statement for every origin-symmetric planar body.
\end{remark}

\section{Relation to the classical volume Mahler conjecture}
\label{sec:volume}

\subsection{The isotropic-constant factorization}\,

Let $P(K)=|K|\,|K^\circ|$ be the classical volume product. 
Applying \eqref{eq:isotropic-constant} to $K$ and $K^\circ$ gives
\begin{equation}
D_2(K)=(L_KL_{K^\circ})^{2n}P(K)^{n+2},
\label{eq:inertia-factorization-D2}
\end{equation}
and hence
\begin{equation}
\PI(K)=\omega_n^2 (L_KL_{K^\circ})^n P(K)^{\frac{n+2}{2}}.
\label{eq:inertia-factorization-PI}
\end{equation}
As a consequence of Conjecture~\ref{conj:matrix-mahler}, the expected sharp lower bound is
\begin{equation}\label{eq:inertia-mahler-D2}
D_2(K)=\det M(K)\det M(K^{\circ})\ge d_n,
\end{equation}
where $d_n=c_n^n$. Equivalently,
\begin{equation}\label{eq:inertia-mahler-PI}
\PI(K)\ge\omega_n^2d_n^{\,\frac{1}{2}}.
\end{equation}


Even assuming the sharp symmetric Mahler bound $P(K)\ge\frac{4^n}{n!}$,
substituting it and the separate lower bounds for $L_K$ and $L_{K^\circ}$
from \eqref{eq:isotropic-lower-bound} into \eqref{eq:inertia-factorization-PI} yields only
\begin{equation}\label{eq:independent-sharp-bounds}
\PI(K) \ge\frac{1}{(n+2)^n} \left(\frac{4^n}{n!}\right)^{\frac{n+2}{2}}.
\end{equation}
The quotient of the right-hand side of \eqref{eq:independent-sharp-bounds} by $\omega_n^2 d_n^{1/2}$ equals
\begin{equation}\label{eq:independent-bounds-ratio}
    r_n=\frac{(24(n+1))^{\frac{n}{2}}}{(n+2)^{\frac{n}{2}}\omega_n^2 n!},
\end{equation}
and Stirling's formula gives $r_n^{\frac{2}{n}}\longrightarrow\frac{6}{\pi^2}<1$. Thus, the separate lower bounds do not recover the conjectured sharp constant through this factorization.

Nevertheless, the factorization does yield a universal non-sharp lower bound. By Kuperberg's explicit reverse Santal\'o inequality in \cite[Corollary~1.6]{Kup08}, we have
\[
    P(K) \ge\frac{2^n(n!)^2}{(2n)!}\omega_n^2
    \ge2^{-n}\omega_n^2.
\]
Combining this with \eqref{eq:inertia-factorization-PI} and \eqref{eq:isotropic-lower-bound} gives
\begin{equation*}
\PI(K) \ge \omega_n^2\left(\frac{\omega_n}{2^{\frac{n+2}{2}} (n+2)}\right)^n.
\end{equation*}

Conversely, in the planar case, the scalar inertia-volume inequality implies the symmetric Mahler inequality with its sharp constant. Indeed, assume \eqref{eq:inertia-mahler-PI} for \(K\in\cK_e^2\). By \eqref{eq:strong-symmetric-slicing-conjecture-R2} and \eqref{eq:inertia-factorization-PI}, we obtain
\[
\omega_2^2 d_2^{\,\frac{1}{2}}
\leq \PI(K) \leq \omega_2^2 L_{B_\infty^2}^4 P(K)^2.
\]
Since $d_2^{1/2}=\frac{4}{9}$ and $L_{B_\infty^2}^4=\frac{1}{144}$, it follows that $P(K)\geq 8=\frac{4^2}{2!}$,
which is precisely the sharp symmetric Mahler inequality in $\mathbb{R}^2$.

This argument is specific to dimension two. In fact, recall that
\[
L_{B_\infty^n}^2=\frac{1}{12},
\qquad
L_{B_1^n}^2=\frac{(n!)^{\frac{2}{n}}}{2(n+1)(n+2)}.
\]
While \(L_{B_1^2}=L_{B_\infty^2}\), we have \(L_{B_1^n}<L_{B_\infty^n}\) for \(n\geq3\). Thus, even assuming the strong symmetric slicing conjecture, separate sharp upper bounds for \(L_K\) and \(L_{K^\circ}\) do not recover the sharp Mahler inequality from the planar argument in dimensions \(n\geq3\).

There is, however, a different implication that uses the full matrix inequality in one higher dimension and requires no isotropic constants.

\subsection{The cylinder argument}\,

Let $K\in\cK_e^n$ and denote $C=K\times[-1,1]\subset\R^{n+1}$.

\begin{lemma}
\label{lem:cylinder}
The moment matrices of $C$ and its polar are
\begin{equation}
\label{eq:cylinder-matrix}
M(C)
=\begin{pmatrix}
2M(K)&0\\
0&\displaystyle\frac23|K|
\end{pmatrix}
\end{equation}
and
\begin{equation}
\label{eq:polar-cylinder-matrix}
M(C^\circ)
=\begin{pmatrix}
\displaystyle\frac2{n+3}M(K^\circ)&0\\[5pt]
0&\displaystyle
\frac{4n!}{(n+3)!}|K^\circ|
\end{pmatrix}.
\end{equation}
\end{lemma}

\begin{proof}
The first formula follows from Fubini's theorem. The mixed blocks vanish by reflection in the last coordinate.
The support function of $C$ is $h_C(y,s)=h_K(y)+|s|$. Hence 
$$C^\circ=\{(y,s):h_K(y)+|s|\leq1\}.$$
For $|s|\leq1$, the $y$-section is $(1-|s|)K^\circ$. The upper-left block is therefore
\[
2\int_0^1(1-s)^{n+2}\,ds\,M(K^\circ)
=\frac2{n+3}M(K^\circ).
\]
For the final entry, we have
\[
\begin{aligned}
\int_{C^\circ}s^2\,dy\,ds
&=2|K^\circ|\int_0^1s^2(1-s)^n\,ds
=\frac{4n!}{(n+3)!}|K^\circ|.
\end{aligned}
\]
The mixed blocks again vanish by reflection in $s$.
\end{proof}

\begin{proof}[Proof of Theorem~\ref{thm:volume-implication}]
Apply the dimension-$(n+1)$ matrix inequality to $C$ and take its final diagonal entry. By Lemma~\ref{lem:cylinder},
\[
\frac{4n!}{(n+3)!}|K^\circ|
\geq c_{n+1}\frac3{2|K|}.
\]
It follows from $c_{n+1}=\frac{2^{2n+3}}{3(n+3)!}$ that
\[
\frac{8n!}{3(n+3)!}P(K)
\geq \frac{2^{2n+3}}{3(n+3)!}.
\]
Hence, we have $P(K)\geq\frac{4^n}{n!}$.
\end{proof}

\begin{corollary}
\label{cor:all-dimensions}
If the matrix inertia Mahler inequality holds in every dimension, then the symmetric volume Mahler inequality holds in every dimension.
\end{corollary}

The full block calculation provides a more precise relation.

\begin{proposition}
\label{prop:cylinder-decomposition}
For a fixed $K\in\cK_e^n$, the matrix inequality
\[
M(C^\circ)\succeq c_{n+1}M(C)^{-1},
\qquad C=K\times[-1,1],
\]
is equivalent to the conjunction of
\[
M(K^\circ)\succeq c_nM(K)^{-1}\quad
\text{and}\quad P(K)\geq\frac{4^n}{n!}.
\]
\end{proposition}

\begin{proof}
Both matrices are block diagonal. The upper-left block inequality is
\[
\frac2{n+3}M(K^\circ)
\succeq
\frac{c_{n+1}}2M(K)^{-1}.
\]
Since $\frac{n+3}{4}c_{n+1}=c_n$,
this is exactly the dimension-$n$ matrix inequality. The last-coordinate inequality is exactly the volume inequality, as computed above.
\end{proof}

The scalar consequences are worth recording explicitly. Lemma~\ref{lem:cylinder} gives
\begin{equation}
\label{eq:cylinder-trace}
\mathcal T_2(C)
=\frac4{n+3}\mathcal T_2(K)+\frac{8n!}{3(n+3)!}P(K)
\end{equation}
and
\begin{equation}
\label{eq:cylinder-determinant}
\begin{aligned}
\det M(C)\det M(C^\circ)
={}&\left(\frac4{n+3}\right)^n
\frac{8n!}{3(n+3)!}\det M(K)\det M(K^\circ)\,P(K).
\end{aligned}
\end{equation}
Hence, a scalar lower bound for the cylinder couples the volume product to a scalar moment functional of the base. In contrast, the matrix inequality separates the last-coordinate block and yields the sharp volume bound directly.

\begin{remark}
The proof in Section~\ref{sec:unconditional} is not an independent proof of the classical unconditional volume inequality. Instead, it makes use of that inequality in dimension $n+2$.
\end{remark}


Suppose that $P(K)=\frac{4^n}{n!}$ and the matrix inequality holds for $C=K\times[-1,1]$. Then the last coordinate is a zero direction of $\Delta_{n+1}(C)=M(C^\circ)-c_{n+1}M(C)^{-1}$.
For a positive-semidefinite matrix, a zero quadratic direction belongs to the kernel. However, a nontrivial kernel does not in general imply that the entire matrix is zero.

This is not the same as equality in the trace or determinant bound. Under the matrix lower bound, equality in either scalar bound forces all eigenvalues to equal the lower constant. The cylinder argument instead detects only one zero direction of the matrix difference.
Consequently, a classification of full matrix equality alone does not automatically classify volume equality through the cylinder construction.

\section{Further problems}
\label{sec:further}

The planar and unconditional results suggest a rigidity statement stronger than the expected classification of full matrix equality.

\begin{problem}
\label{prob:kernel-rigidity}
Assume that the matrix inertia Mahler inequality holds for $K\in\cK_e^n$. Does
\[
\ker\bigl(M(K^\circ)-c_nM(K)^{-1}\bigr)\neq\{0\}
\]
force $K$ to be a linear image of a Hanner polytope?
\end{problem}

The answer is affirmative in dimension two and within the unconditional linear-image class. In those settings, the matrix difference is either zero or positive definite.

The trace formulation also raises a separate question. While the determinant lower bound implies the trace lower bound, a proof of the latter may require less directional information.

\begin{problem}
\label{prob:trace-mahler}
Does every $K\in\cK_e^n$ satisfy
\[
\int_K\int_{K^\circ}\langle x,y\rangle^2\,dy\,dx
\geq
\frac{n\,2^{2n+1}}{3(n+2)!}?
\]
Are its equality cases precisely the linear images of Hanner polytopes?
\end{problem}

The inequality in Problem~\ref{prob:trace-mahler} is a consequence of the determinant inertia Mahler conjecture, and hence of Conjecture~\ref{conj:matrix-mahler}.


It is also natural to ask for nonsymmetric analogues of the inertia Mahler conjecture. For any $K\in\cK^n$, let $s(K)$ denote its Santal\'o point and set
\[
K^s=(K-s(K))^\circ,
\qquad P_s(K)=|K|\,|K^s|,
\qquad \PI^s(K)=\VI(K)\VI(K^s).
\]
Similar to the symmetric case, we define
\begin{equation*}
D_2^s(K)=\det M(K)\det M(K^s)=\bigl(L_KL_{K^s}\bigr)^{2n}P_s(K)^{n+2}.
\end{equation*}
We propose the following nonsymmetric inertia Mahler conjecture.

\begin{conjecture}\label{conj:nonsymmetric-inertia-mahler}
For every \(K\in\cK^n\),
\[
D_2^s(K)\geq \widetilde d_n,
\]
where $\widetilde d_n=D_2^s(\Delta_n)$. Equivalently,
\[
\PI^s(K)\geq\omega_n^2 \widetilde{d}_n^{\,\frac{1}{2}}.
\]
Equality holds if and only if \(K\) is a simplex.
\end{conjecture}


The preceding results also suggest the following Mahler-type conjectures for the isotropic constant.

\begin{conjecture}\label{conj:isotropic-mahler}
For every \(K\in\cK^n\),
\[
L_KL_{K^s}\leq L_{\Delta_n}^2,
\]
with equality if and only if \(K\) is a simplex. For every \(K\in\cK_e^n\),
\[
L_KL_{K^\circ}\leq L_{B_\infty^n}L_{B_1^n},
\]
with equality if and only if \(K\) is a linear image of a Hanner polytope.
\end{conjecture}

By \eqref{eq:strong-slicing-conjecture-R2} and \eqref{eq:strong-symmetric-slicing-conjecture-R2}, both statements hold in dimension two, with extremizers given by triangles and parallelograms, respectively.

Assuming Conjecture~\ref{conj:isotropic-mahler}, the symmetric and nonsymmetric scalar inertia Mahler conjectures would imply their respective classical Mahler conjectures. In the symmetric case, this is another route to the classical Mahler conjecture; it uses an upper bound for the isotropic constants and is different from the dimension-raising matrix argument of Theorem~\ref{thm:volume-implication}.

\section*{AI disclosure}

This paper grew out of our study of dual quermassintegrals \cite{LWZ26}. In the course of that work, Hadwiger's paper \cite{Had56} led us to study the Brunn-Minkowski inequality for $M(K)$, and the recent proof of Ball's conjectured Santal\'o-type inequality by B\"or\"oczky, Patsalos and Saroglou \cite{BPS26} led us naturally to the Mahler conjecture for $M(K)$. The proof of the planar case was discovered by ChatGPT-6.1 Sol. We take full responsibility for the content of this paper.

\end{document}